\documentclass{article}
\usepackage{amsmath}
\usepackage{amsfonts}
\usepackage{amsthm}
\usepackage{amssymb}
\usepackage{enumerate}
\usepackage{multicol}
\usepackage{comment}

\newtheorem{thm}{Theorem}[section]
\newtheorem{prop}[thm]{Proposition}

\newtheorem{cor}[thm]{Corollary}
\newtheorem{lem}[thm]{Lemma}

\newtheorem*{thmnn}{Theorem}

\theoremstyle{definition}
\newtheorem{defn}[thm]{Definition}
\newtheorem{rmk}[thm]{Remark}

\begin{document}

\title{Trilinear Rankin--Cohen Brackets via Representation Theory}

\author{Andrei Mandelshtam and Shaul Zemel}

\maketitle

\section*{Introduction}

Given two modular forms $f$ and $g$, of respective weights $k$ and $\ell$, their product $fg$ is a modular form of weight $k+\ell$. The derivative, however, transforms modular forms into so-called quasi-modular forms. These were defined in \cite{[KZ]} (following the constructions from the seminal paper \cite{[Za]}) and are related, for subgroups of $\operatorname{SL}_{2}(\mathbb{Z})$, to the Serre derivative. These notions were further studied in \cite{[MR1]}, \cite{[MR2]}, \cite{[Ze2]}, \cite{[Ze3]}, and many others.

Although derivatives of modular forms are not themselves modular, they can be combined to become modular (such combinations are called \emph{modular linear differential operators} in \cite{[NSZ]} and others). In \cite{[R2]} the set of all multivariate polynomials of modular forms and their derivatives which themselves turn out to be modular forms is completely described as the set of all ``admissible'' polynomials, balanced correctly with respect to the degree. These are, in turn, polynomials of three types of Wronskian-type functions, themselves written explicitly as specific polynomials of the forms and their derivatives. However, the paper \cite{[R2]} does not provide explicit examples of such polynomials, nor does it describe those which have better properties than others.

The most well-known and classical explicit way to do so is the Rankin--Cohen bracket, mentioned briefly in \cite{[R2]} and described in more detail in \cite{[C]}. For each real number $k$ and subgroup $\Gamma\subseteq\operatorname{SL}_{2}(\mathbb{R})$, we denote by $\mathcal{M}_{k}(\Gamma)$ the space of modular forms of weight $k$ with respect to $\Gamma$. If $\ell$ is another such weight, the $m$th Rankin--Cohen bracket is the operator $[\cdot,\cdot]_{m}:\mathcal{M}_{k}(\Gamma)\times\mathcal{M}_{\ell}(\Gamma)\to\mathcal{M}_{k+\ell+2m}(\Gamma)$ defined by \[[f,g]_{m}:=\sum_{r=0}^{m}(-1)^{m-r}\binom{m}{r}\frac{(k+m-1)!}{(k+r-1)!}\frac{(\ell+m-1)!}{(\ell+m-r-1)!}f^{(r)}g^{(m-r)},\] in which we adopt the extension, to be used throughout in this paper, of the notation $\frac{(x+n)!}{x!}$ for $\prod_{q=1}^{n}(x+q)$ to allow $x$ to be any real number.

The definition of the Rankin--Cohen brackets was generalized in several directions. Its relations with respect to the Petersson inner product were considered in \cite{[H]}. These were recently related to Racah polynomials in \cite{[LP]}, with further identities established in \cite{[Do]}. We also mention their modification defined in \cite{[KK]} in relation to extremal quasi-modular forms, investigated further in \cite{[P]}. There are also definitions for other types of modular forms, like Siegel modular forms, as defined in \cite{[CE]} and \cite{[EI]}, and applied in \cite{[JS]} in relation to the results of \cite{[H]} and \cite{[Ko1]} (see also \cite{[Ko2]} and \cite{[Ko3]}). A different approach is introduced in \cite{[B]} (see also \cite{[T]} for the same methods). There is also the recent construction of these operators for Hermitian modular forms in \cite{[Du]}, and this list is not comprehensive.

After its introduction, the modularity of the Rankin--Cohen bracket was proved in several different ways, one of which is through the relation between derivatives and the weight raising operators of Shimura and Maass (see \cite{[Ze3]} and the references therein). We will obtain yet another proof of this result using the representation theory of $\operatorname{SL}_{2}(\mathbb{C})$ (in the spirit of \cite{[CvdG]}), via the construction of vector-valued modular forms presented in \cite{[Ze2]} (see also \cite{[P]} for a related construction). The idea is that tensor products of two finite-dimensional irreducible representations of this group contain the trivial one only in specific situations. The fact that tensor products of three such representations can contain the trivial one with multiplicity at most one yields, in a similar manner, trilinear operators on modular forms.

We note that the recent paper \cite{[KP]} also investigates connections between Rankin--Cohen brackets and representation theory, but the approach that we take in this paper is different and unrelated.

\smallskip

To state our results in more detail, we need some notation. Let $V_{m}$ denote the unique irreducible $(m+1)$-dimensional representation of $\operatorname{SL}_{2}(\mathbb{C})$. For a modular form $f\in\mathcal{M}_{k}(\Gamma)$, its $m$th derivative is a quasi-modular form of weight $k+2m$ and depth at most $m$. Theorem 2.3 of \cite{[Ze2]} attaches to this quasi-modular form a vector-valued modular form $F$ of weight $k+m$ and representation $V_{m}$ with respect to $\Gamma$, whose form is given in Theorem \ref{constVVMF} below.

If we take another modular form, say $g\in\mathcal{M}_{\ell}(\Gamma)$, differentiating $m$ times yields a quasi-modular form of weight $\ell+2m$ and depth at most $m$, and with it the vector-valued modular form $G$ of weight $\ell+m$ and representation $V_{m}$. Now, as $V_{m}$ is self-dual and irreducible, the tensor product $V_{m} \otimes V_{m}$ contains a unique copy of the trivial representation, which we write here as $V_{0}$ (equivalently, there is a non-zero equivariant pairing $V_{m} \times V_{m} \to V_{0}$, which is unique up to scalars). Simple properties of modular forms with representations then imply that the pairing of $F$ and $G$ produces a modular form of weight $k+\ell+2m$ (with the trivial representation), and evaluating it produces $[f,g]_{m}$. The fact that $V_{m} \otimes V_{n}$ contains $V_{0}$ if and only if $m=n$ is related to the fact that the Rankin--Cohen bracket $[\cdot,\cdot]_{m}$ is, generically, the unique bilinear combination of derivatives that produces an operator $\mathcal{M}_{k}(\Gamma)\times\mathcal{M}_{\ell}(\Gamma)\to\mathcal{M}_{k+\ell+2m}(\Gamma)$ up to scalar multiples. We prove this in Theorem \ref{unique} below.

\smallskip

Using this idea, any explicit combination involving an equivariant relation between a tensor product of several such irreducible representations and $V_{0}$ will produce a multilinear operator on modular forms. The classical fact that the tensor product $V_{m} \otimes V_{n}$ is multiplicity-free implies (with the self-duality mentioned above) that in the triple tensor product $V_{m} \otimes V_{n} \otimes V_{s}$ there exists a single copy of $V_{0}$ in the case that $V_{s}$ appears in $V_{m} \otimes V_{n}$, and none otherwise. In the former case we call the triple $(m,n,s)$ \emph{representation-compatible}. This is described by several equivalent conditions, and in particular $m+n+s$ is an even number $2D$ with $D\geq\max\{m,n,s\}$---see Lemma \ref{repcomp}, Definition \ref{msnrc}, and Remark \ref{ineqs} below).

This mechanism thus produces the following explicit trilinear operators, as we prove in Theorem \ref{tripop} below.
\begin{thmnn}
Let $(m,n,s)$ be a representation-compatible triple which sums to $2D$. Then for any three weights $k$, $\ell$, and $p$ from $\mathbb{R}$, and subgroup $\Gamma\subseteq\operatorname{SL}_{2}(\mathbb{R})$, we have the operator $[\cdot,\cdot,\cdot]_{m,n,s}:\mathcal{M}_{k}(\Gamma)\times\mathcal{M}_{\ell}(\Gamma)\times\mathcal{M}_{p}(\Gamma)\to\mathcal{M}_{k+\ell+p+2D}(\Gamma)$ defined by
\begin{align*}
[f,g,h]_{m,n,s}:= & \sum_{a+b+c=D}\sum_{r}(-1)^{r+c}\binom{D-s}{r}\binom{D-m}{b-r}\binom{D-n}{m-a-r}\times \\ \times & \frac{(k+m-1)!}{(k+a-1)!}\frac{(\ell+n-1)!}{(\ell+b-1)!}\frac{(p+s-1)!}{(p+c-1)!}f^{(a)}g^{(b)}h^{(c)}.
\end{align*}
\end{thmnn}
For obtaining the explicit formula, we define the explicit embedding of $V_{s}$ into $V_{m} \otimes V_{n}$, and then apply the pairing, on this tensor representation, between $F \otimes G$ (of weight $k+\ell+m+n$) and the image of the lift $H$ (of weight $p+s$ and representation $V_{s}$) of the $s$th derivative of $h$ from $V_{s}$ into $V_{m} \otimes V_{n}$.

As with the Rankin--Cohen bracket, the fact that $V_{m} \otimes V_{n} \otimes V_{s}$ can contain the trivial representation with multiplicity at most 1 implies, as we show in Theorem \ref{unique} below, that for generic weights the only trilinear operator $\mathcal{M}_{k}(\Gamma)\times\mathcal{M}_{\ell}(\Gamma)\times\mathcal{M}_{p}(\Gamma)\to\mathcal{M}_{k+\ell+p+2D}(\Gamma)$ involving products of the derivatives $\{f^{(a)}\}_{a=0}^{m}$, $\{g^{(b)}\}_{b=0}^{n}$, and $\{h^{(c)}\}_{c=0}^{s}$, is, again up to scalar multiples, our operator $[f,g,h]_{m,n,s}$. This uniqueness also implies that simultaneously interchanging the modular forms together with the parameters only affects the result by a scalar, and we determine this scalar in Proposition \ref{symmetry} below.

We note that for some weights and groups the space of modular forms can be $\{0\}$. In order to avoid questions arising from such situations, we consider our constructions as formal operators---this is explained in more detail in Remarks \ref{formalops} and \ref{asops} below. The ``generic setting'' mentioned in the uniqueness results is related to the fact that in non-positive weights, Bol's identity shows that the derivative of the appropriate order of a modular form is, in fact, again modular. We present what happens when this identity can be invoked in Remarks \ref{Bol}, \ref{Bolext}, \ref{BolG}, \ref{tripBol}, \ref{BolandRC}, and \ref{finalBol}, as well as Lemma \ref{iBol} and Corollary \ref{RCBol}.

\smallskip

Now, for fixed $D$, there are many representation-compatible triples that sum to $2D$. The natural question to ask then is whether the resulting operators, perhaps with some fixed bounds on the orders of the derivatives of the modular forms appearing in them, are linearly independent, and whether they span, for generic $k$, $\ell$, $p$, and $\Gamma$, the space of all possible trilinear differential operators $\mathcal{M}_{k}(\Gamma)\times\mathcal{M}_{\ell}(\Gamma)\times\mathcal{M}_{p}(\Gamma)\to\mathcal{M}_{k+\ell+p+2D}(\Gamma)$. We prove that linear dependencies exist, namely if $(m-1,n,s)$, $(m,n-1,s)$, and $(m,n,s-1)$ are all representation-compatible, then the associated operators are linearly dependent, and span a space of dimension 2.

As for spanning, there are two multilinear constructions in the literature. One is in terms of polynomials in certain parameters, which is presented in \cite{[L]} and is proved to span all possible operators. The other one is in terms of repeated Rankin--Cohen brackets---for example, the operator $(f,g,h)\mapsto[[f,g]_{t},h]_{q}$ is trilinear and takes $\mathcal{M}_{k}(\Gamma)\times\mathcal{M}_{\ell}(\Gamma)\times\mathcal{M}_{p}(\Gamma)\to\mathcal{M}_{k+\ell+p+2t+2q}(\Gamma)$. We prove that our operators explicitly span all the trilinear ones from \cite{[L]} (hence span all the possible trilinear differential operators), and show how to expand the double Rankin--Cohen brackets using them---see Propositions \ref{forLee} and \ref{twiceRC} below.

\smallskip

We mention two questions that arise from our construction: First, whether there are alternative ways to describe them, and second, how they can be extended to multilinear operators involving four modular forms or more. While the embedding $V_{s} \to V_{m} \otimes V_{n}$ and the pairing on that tensor product yield the most computationally effective way, there are several alternative ways for describing $[f,g,h]_{m,n,s}$ in terms of $F$, $G$, and $H$. Another one involves the projection from $V_{m} \otimes V_{n}$ onto $V_{s}$ that is dual to our embedding, which turns out useful for establishing uniqueness, and we therefore evaluate it explicitly. Finally, a symmetric description is given by a canonical embedding $V_{0} \hookrightarrow V_{m} \otimes V_{n} \otimes V_{s}$, which turns out to be the correct tool for introducing the natural quadrilinear operators, which we carry out in the subsequent paper \cite{[MZ]} (with some results on multilinear operators involving any number of modular forms).

\smallskip

This paper is divided into 4 sections. Section \ref{RepsSL2} introduces modular forms (including the vector-valued ones) and the representations $\{V_{m}\}_{m=0}^{\infty}$, as well as our proof of the modularity of the Rankin--Cohen brackets. Section \ref{TensProd} presents the representation-compatible triples, and given such a triple $(m,n,s)$, it describes the explicit embedding of $V_{s}$ into $V_{m} \otimes V_{n}$ and proves the form of the corresponding trilinear operators and the symmetry properties. Section \ref{LinDep} investigates the behavior with respect to the maps $V_{m-1} \to V_{m}$, the linear dependencies, and the dimensions of the spaces of operators of a fixed degree with fixed bounds on the derivatives. Finally, Section \ref{AltConst} contains the dual operators for alternative constructions of the trilinear operators, and proves the uniqueness results.

\smallskip

The research was conducted at and fully supported by the 2024 Hebrew University of Jerusalem REU in the Einstein Institute of Mathematics. We are deeply grateful to Ari Shnidman for organizing and to George Peterzil for co-running the program. They also thank X. Zhang for suggesting the $p$-adic continuity properties recorded in Remarks \ref{pcontRC} and \ref{contp}, as well as V. Dotsenko for referring us to \cite{[Do]} and \cite{[LP]}. Special thanks are due to J. H. Bruinier, for introducing us to \cite{[L]}.

\textbf{AI Statement:} AI tools were used exclusively to review the manuscript for readability and consistency of terminology and notation.

\section{The Representations of $\operatorname{SL}_{2}(\mathbb{C})$ \label{RepsSL2}}

This section introduces the irreducible representations of $\operatorname{SL}_{2}(\mathbb{C})$ and some of their properties. The results here are well-known and mostly classical, and they are presented mainly for fixing the notation to be used in the rest of the paper.

\smallskip

We denote by $V_{1}$ the standard representation of $\operatorname{SL}_{2}(\mathbb{C})$ on $\mathbb{C}^{2}$, as matrices acting on vectors of length 2. The Lie algebra $\mathfrak{sl}_{2}(\mathbb{C})$, which is the space of traceless $2\times2$ matrices, is of dimension 3, and is typically expressed as generated by the semi-simple element $W:=\binom{1\ \ \ 0\ }{0\ \ -1}$ and the two (dual) nilpotent elements $X:=\binom{0\ \ 1}{0\ \ 0}$ and $Y:=\binom{0\ \ 0}{1\ \ 0}$ (these are usually denoted by $H$, $E$, and $F$ respectively, but since in this paper $F$ and $H$ will denote vector-valued modular forms, we changed the notation here). The standard commutation relations are
\begin{equation}
[W,X]=2X,\qquad[W,Y]=-2Y,\qquad\mathrm{and}\qquad[X,Y]=W, \label{commrels}
\end{equation}
which follow from the fact that the standard basis vectors $u:=\binom{1}{0}$ and $v:=\binom{0}{1}$ of $V_{1}$ are eigenvectors of $W$ with eigenvalues 1 and $-1$ respectively, with $X$ annihilating $u$ and taking $v$ to $u$, while $Y$ kills $v$ and sends $u$ to $v$.

This standard choice of basis for $\mathfrak{sl}_{2}(\mathbb{C})$ is related to the choice of the standard basis of $V_{1}=\mathbb{C}^{2}$. We will, however, work with a different basis for $V_{1}$ (see Theorem \ref{constVVMF} below), for which it will be more convenient to use a different basis for $\mathfrak{sl}_{2}(\mathbb{C})$. To do this, we use the following simple lemma.
\begin{lem}
Let $\widetilde{u}$ and $\widetilde{v}$ form a basis for $\mathbb{C}^{2}$.
\begin{enumerate}[$(i)$]
\item There exist unique $2\times2$ matrices $\widetilde{W}$, $\widetilde{X}$, and $\widetilde{Y}$ such that
\begin{align*}
\widetilde{W}\widetilde{u}=\widetilde{u},\qquad & \qquad\widetilde{W}\widetilde{v}=-\widetilde{v}, \\
\widetilde{X}\widetilde{u}=0,\qquad & \qquad\widetilde{X}\widetilde{v}=\widetilde{u}, \\
\widetilde{Y}\widetilde{u}=\widetilde{v},\qquad & \qquad\widetilde{Y}\widetilde{v}=0.
\end{align*}
\item The matrices $\widetilde{W}$, $\widetilde{X}$, and $\widetilde{Y}$ are traceless, and span $\mathfrak{sl}_{2}(\mathbb{C})$, with $\widetilde{W}$ being semi-simple while $\widetilde{X}$ and $\widetilde{Y}$ are nilpotent and dual.
\item These matrices satisfy the commutation relations from Equation \eqref{commrels}.
\end{enumerate} \label{altbas}
\end{lem}
Indeed, part $(i)$ of Lemma \ref{altbas} is simple linear algebra, part $(ii)$ is an easy consequence of part $(i)$, and part $(iii)$ follows by evaluating all the compositions on the basis elements $\widetilde{u}$ and $\widetilde{v}$.

The elements with which we shall work will be the following ones.
\begin{defn}
Let $\mathcal{H}:=\{\tau\in\mathbb{C}\;|\;\Im\tau>0\}$ be the \emph{upper half-plane}, take $\tau\in\mathcal{H}$, and set $\widetilde{u}=u$ and $\widetilde{v}=v_{\tau}:=\binom{\tau}{1}=v+\tau u$. We define $W_{\tau}$, $X_{\tau}$, and $Y_{\tau}$ to be $\widetilde{W}$, $\widetilde{X}$, and $\widetilde{Y}$ from Lemma \ref{altbas} respectively, for this basis. \label{bastau}
\end{defn}
The matrices from Definition \ref{bastau} are given explicitly by \[W_{\tau}:=W-2\tau X,\qquad X_{\tau}:=X,\quad\mathrm{and} \qquad Y_{\tau}:=Y+\tau W-\tau^{2}X\] (the latter matrix is $\binom{\tau\ \ -\tau^{2}}{1\ \ -\tau\ }$, which shows up often in the theory of modular forms from the point of view of $\mathcal{H}$ as the classifying space of complex structures on $\mathbb{R}^{2}$ or as the symmetric space of the orthogonal group of signature $(2,1)$---see, e.g., Section 1.1 of \cite{[Ze1]}, among many other references). In particular we may remove the index $\tau$ from $X_{\tau}$ in what follows. Our choice of basis is the one showing up in Theorem \ref{constVVMF} below.

\smallskip

For every integer $m\geq0$, we define $V_{m}$ to be the $m$th symmetric power of $V_{1}$, namely $V_{m}:=\operatorname{Sym}^{m}(V_{1})$, as a representation of $\operatorname{SL}_{2}(\mathbb{C})$. The formal definition is the quotient of the $m$th tensor power modulo the natural action of the symmetric group $S_{m}$, namely $V_{m}=V_{1}^{\otimes m}/S_{m}$. In particular, the trivial representation is $V_{0}$ in this notation. These representations are useful due to the following classical result.
\begin{thm}
Every finite-dimensional irreducible continuous representation of $\operatorname{SL}_{2}(\mathbb{C})$ is isomorphic to $V_{m}$ for some $m$. \label{irreps}
\end{thm}
Theorem \ref{irreps} implies that in finite dimensions, the irreducible continuous representations of $\operatorname{SL}_{2}(\mathbb{C})$ are also the irreducible algebraic ones. The fact that $\dim V_{m}=m+1$ makes $m$ unique in Theorem \ref{irreps}.

One consequence of Theorem \ref{irreps} is that each $V_{m}$ is isomorphic to its dual representation. This is equivalent to $V_{m}$ carrying an $\operatorname{SL}_{2}(\mathbb{C})$-equivariant pairing $V_{m} \times V_{m} \to V_{0}$. As we will be using explicit formulae in this paper, we now turn to describing the precise definitions, notations, and normalizations.

Recall that elements of $V_{1}$ are vectors of length 2, and set, for two such vectors $\xi$ and $\zeta$, their pairing to be minus the determinant of the matrix that they form, namely we define
\begin{equation}
\langle\xi,\zeta\rangle_{1}:=-\det(\xi\ \ \zeta)=\beta\gamma-\alpha\delta\qquad\mathrm{when\ }\textstyle\xi=\binom{\alpha}{\beta}\mathrm{\ and\ }\zeta=\binom{\gamma}{\delta}. \label{pairV1}
\end{equation}
As the action of $\operatorname{SL}_{2}(\mathbb{C})$ amounts to multiplying a vector in $V_{1}$ by an element of $\operatorname{SL}_{2}(\mathbb{C})$ from the left, the fact that this pairing is $\operatorname{SL}_{2}(\mathbb{C})$-equivariant follows directly from the multiplicativity of the determinant. Moreover, this pairing is anti-symmetric (hence in particular every vector pairs with itself to 0), and we have $\langle v_{\tau},u \rangle_{1}=1$ (and thus $\langle u,v_{\tau} \rangle_{1}=-1$).

The definition of the $m$th symmetric power as the quotient of the $m$th tensor power by $S_{m}$ allows us to present it as spanned by formal products. Hence $V_{m}$ is vectors of the form $\prod\limits_{i=1}^{m}\xi_{i}$ with $\xi_{i} \in V_{1}$ for all $1 \leq i \leq m$. This product represents the image, inside $V_{m}$, of the tensor product $\xi_{1}\otimes\ldots\otimes\xi_{m} \in V_{1}^{\otimes m}$ (and of any reordering thereof).

However, in characteristic 0 the $m$th symmetric power has a natural lift into the $S_{m}$-invariant part of the $m$th tensor power. To identify $V_{m}$ with a sub-representation of $V_{1}^{\otimes m}$, we lift the product $\prod\limits_{i=1}^{m}\xi_{i}$, with $\xi_{i} \in V_{1}$ for all $i$ as above, to the $S_{m}$-invariant element $\frac{1}{m!}\sum\limits_{\sigma \in S_{m}}\xi_{\sigma(1)}\otimes\ldots\otimes\xi_{\sigma(m)}$ of $V_{1}^{\otimes m}$, which indeed projects onto $\prod\limits_{i=1}^{m}\xi_{i}$ in the quotient.

We can now define the normalized pairing on $V_{m}$.
\begin{defn}
Set $\langle\cdot,\cdot\rangle_{m}:V_{m} \times V_{m} \to V_{0}$ to be the restriction of the pairing on $V_{1}^{\otimes m}$, arising from the pairing from Equation \eqref{pairV1} on each component, to $S_{m}$-invariant vectors, via the isomorphism with $V_{m}$. \label{pairdef}
\end{defn}

Recall that from the basis $\{v_{\tau},u\}$ for $V_{1}$ we get the basis $\{v_{\tau}^{r}u^{m-r}\}_{r=0}^{m}$ for $V_{m}$, and that $\delta_{i,j}$ is the Kronecker delta symbol, which equals 1 when $i=j$ and 0 otherwise (a notation that will be used throughout the paper). The formula for the pairing from Definition \ref{pairdef} is thus the following one.
\begin{prop}
For $\xi_{i}$ as above, with $\xi=\prod_{i=1}^{m}\xi_{i}$, and other vectors $\{\zeta_{i}\}_{i=1}^{m}$ yielding the product $\zeta=\prod_{i=1}^{m}\zeta_{i}$, the pairing of these products is given by
\begin{align*}
\langle\xi,\zeta\rangle_{m}&=\textstyle{\frac{1}{m!}\sum\limits_{\sigma \in S_{m}}\prod_{i=1}^{m}\langle\xi_{i},\zeta_{\sigma(i)}\rangle} \\
&=\textstyle{\frac{(-1)^{m}}{m!}\sum\limits_{\sigma \in S_{m}}\prod_{i=1}^{m}\det(\xi_{i}\ \ \zeta_{\sigma(i)})}.
\end{align*}
In particular we have, for every two integers $0\leq r,t\leq m$, the equality \[\langle v_{\tau}^{r}u^{m-r},v_{\tau}^{t}u^{m-t} \rangle_{m}=\textstyle{(-1)^{t}\delta_{r+t,m}\big/\binom{m}{r}}.\] \label{pairVm}
\end{prop}

\begin{proof}
The first pairing equals $\frac{1}{(m!)^{2}}\sum_{\rho \in S_{m}}\sum_{\eta \in S_{m}}\prod_{i=1}^{m}\langle\xi_{\rho(i)}\ \ \zeta_{\eta(i)}\rangle$ by Equation \eqref{pairV1} and Definition \ref{pairdef}. For every $\sigma \in S_{m}$ the set of $m!$ pairs $(\rho,\eta)$ such that $\eta=\sigma\rho$ yields $m!$ times the summand associated with $\sigma$, and the result follows.

For the second part, we express the product $v_{\tau}^{r}u^{m-r}$ as arising from $\xi_{i}=v_{\tau}$ for $1 \leq i \leq r$ and $\xi_{i}=u$ for $r<i \leq m$, and for $v_{\tau}^{t}u^{m-t}$ we take $\zeta_{i}=u$ for $1 \leq i \leq m-t$ and $\zeta_{i}=v_{\tau}$ for $m-t<i \leq m$. Then, when $t>m-r$, for every $\sigma \in S_{m}$ we have at least one multiplier of $\langle v_{\tau},v_{\tau} \rangle_{1}=0$, and if $t<m-r$ then there is at least one occurrence of $\langle u,u \rangle_{1}=0$. Hence the pairing in question indeed vanishes unless $t+r=m$.

We thus assume that $t+r=m$, and then all the permutations $\sigma$ that satisfy $\sigma(i) \leq r$ when $i \leq r$ and $\sigma(i)>r$ when $i>r$ yield the same term, and the other ones vanish by the same reasoning as above. The number of permutations with non-vanishing contributions is $r!(m-r)!$ such permutations, and each one yields the product of $r$ instances of $\langle v_{\tau},u \rangle_{1}=1$ and $t=m-r$ occurrences of $\langle u,v_{\tau} \rangle_{1}=-1$. We plug these expressions into the first asserted equation to get \[\textstyle{\langle v_{\tau}^{r}u^{m-r},v_{\tau}^{t}u^{m-t}\rangle=\frac{1}{m!}(r!(m-r)!(-1)^{m-r})=(-1)^{t}\big/\binom{m}{r}},\] as desired. This proves the proposition.
\end{proof}

\begin{rmk}
It is clear that the pairing from Proposition \ref{pairVm} is symmetric when $m$ is even and anti-symmetric when $m$ is odd. In the former case, it always has the maximal Witt index $\frac{m}{2}$ over $\mathbb{Q}$, with the signature being $\big(\frac{m}{2}+1,\frac{m}{2}\big)$ if $m$ is divisible by 4 and $\big(\frac{m}{2},\frac{m}{2}+1\big)$ if $m$ is congruent to 2 modulo 4 (by the sign of the pairing of $v_{\tau}^{m/2}u^{m/2}$ with itself). \label{parity}
\end{rmk}

\smallskip

We will later need to check that certain maps of representations are equivariant. It is much easier to do so using the Lie algebra action of $\mathfrak{sl}_{2}(\mathbb{C})$ rather than the group action of $\operatorname{SL}_{2}(\mathbb{C})$. The former acts on tensor products, hence also on the symmetric powers arising as their quotients, via the Leibniz rule. It follows that the elements $W_{\tau}$, $X$, and $Y_{\tau}$ from Definition \ref{bastau} take the generator $v_{\tau}^{r}u^{m-r}$ of $V_{m}$ for some $0 \leq r \leq m$ to the respective vectors
\begin{equation}
(m-2r)v_{\tau}^{r}u^{m-r},\qquad rv_{\tau}^{r-1}u^{m-r+1},\qquad\mathrm{and}\qquad(m-r)v_{\tau}^{r+1}u^{m-r-1}. \label{WXYVm}
\end{equation}
In fact, all of our explicit expressions involving vectors from the $V_{m}$'s and the (possibly reducible) representations constructed from them will be written only in terms of (usual or tensor) products of $u$ and $v_{\tau}$ (including powers). The action described in Equation \eqref{WXYVm} can also be presented by making the identifications \[W_{\tau} \sim u\tfrac{\partial}{\partial u}-v_{\tau}\tfrac{\partial}{\partial v_{\tau}},\quad X \sim u\tfrac{\partial}{\partial v_{\tau}},\quad\mathrm{and}\quad Y_{\tau} \sim v_{\tau}\tfrac{\partial}{\partial u}\] (indeed as derivations of order 1, these satisfy the Leibniz rule, and we can directly verify that the commutation relations from Equation \eqref{commrels} hold).

Using the formulae from Equation \eqref{WXYVm}, one can verify directly that the pairings from Definition \ref{pairdef} and Proposition \ref{pairVm} are equivariant. Indeed, the action on the pairing is via the Leibniz rule and the image is the trivial representation, on which all the elements of $\mathfrak{sl}_{2}(\mathbb{C})$ act as 0. This verification therefore amounts to checking that the equality
\begin{equation}
\langle T\lambda,\mu\rangle_{m}+\langle\lambda,T\mu\rangle_{m}=0 \label{actpair}
\end{equation}
holds for all $\lambda,\mu\in V_{m}$ and $T\in\{W_{\tau},X,Y_{\tau}\}$. It suffices to take $\lambda=v_{\tau}^{r}u^{m-r}$ and $\mu=v_{\tau}^{t}u^{m-t}$ to be a pair of basis vectors, with $r$ and $t$ ranging between 0 and $m$. Applying Equation \eqref{WXYVm} and the formula from Proposition \ref{pairVm}, we indeed obtain the vanishing from Equation \eqref{actpair}, after some straightforward calculations.

\smallskip

The group $\operatorname{SL}_{2}(\mathbb{R})$ acts, transitively and with maximal compact stabilizers, on the upper half-plane $\mathcal{H}$ by M\"{o}bius transformations. Namely, $\gamma=\binom{a \ \ b}{c \ \ d}$ takes $\tau\in\mathcal{H}$ to $\gamma\tau:=\frac{a\tau+b}{c\tau+d}\in\mathcal{H}$, with the \emph{factor of automorphy} $j(\gamma,\tau):=c\tau+d$. We can denote the latter expression also as $j_{\gamma}(\tau)$, emphasizing it being a function of $\tau\in\mathcal{H}$, and then the bottom left entry $c$ of the matrix $\gamma$ is just the derivative $j_{\gamma}'$. Using this notation we can define all the following notions directly using the matrix $\gamma$, without having to add notation for its entries.

The main goal of this paper is to investigate operators on modular forms, which in turn produce modular forms as well. Though the modular forms in question are scalar-valued, the construction will involve vector-valued modular forms, with respect to non-trivial representations. We now define these objects, as in \cite{[Ze2]}, \cite{[Ze3]}, and others.
\begin{defn}
Let $\Gamma$ be a discrete subgroup of $\operatorname{SL}_{2}(\mathbb{R})$ such that the quotient $\Gamma\backslash\mathcal{H}$ has finite volume, and let $\rho:\Gamma\to\operatorname{GL}(V)$ be a finite-dimensional representation of $\Gamma$ on a complex vector space $V$. Then, for an integer $k$, a \emph{holomorphic (resp. meromorphic) modular form of weight $k$ and representation $\rho$ with respect to $\Gamma$} is a holomorphic (resp. meromorphic) function $f:\mathcal{H} \to V$ satisfying the equality $f(\gamma\tau)=j(\gamma,\tau)^{k}\rho(\gamma)f(\tau)$ for every $\tau\in\mathcal{H}$ and $\gamma\in\Gamma$, plus some conditions at the cusps of $\Gamma$ in case it has any. We denote the space of such holomorphic forms by $\mathcal{M}_{k}(\Gamma,\rho)$, and the space of meromorphic ones by $\mathcal{M}_{k}^{\mathrm{mer}}(\Gamma,\rho)$. When $V=\mathbb{C}$ and $\rho=\mathbf{1}$, we simply say that $f$ is a \emph{holomorphic (resp. meromorphic) modular form of weight $k$ with respect to $\Gamma$}, and omit the representation from the notation. \label{MFdef}
\end{defn}
We henceforth omit the adjectives holomorphic and meromorphic, as these properties will play no role in what follows. We will write $\mathcal{M}_{k}$ in our results below for easing the notation, but they hold for $\mathcal{M}_{k}^{\mathrm{mer}}$ (and even more general modular forms) with the exact same proofs.
\begin{rmk}
It is quite possible that for a particular choice of $\Gamma$ and $k$, the set $\mathcal{M}_{k}(\Gamma)$ is trivial. For example, this is the case for $\Gamma=\operatorname{SL}_{2}(\mathbb{Z})$, and any odd integer $k$. In cases like these, every linear operator is vacuously an operator on modular forms. To remedy this in statements about uniqueness of differential operators such as Theorem \ref{unique} below, we write $\mathcal{M}_{k}$ with no group specified (our results are also independent of $\Gamma$). Such a statement is an assertion about the coefficients of a formally defined operator rather than about one particular space of functions, and it is not necessarily true that uniqueness still holds after plugging in a concrete $\Gamma$ (as in Definition \ref{MFdef}) and multiplier system. This will be clarified more in Remark \ref{asops} below. \label{formalops}
\end{rmk}
Two well-known and straightforward consequences of the definition are given in the following lemma.
\begin{lem}
Let $\rho$ and $\eta$ be two finite-dimensional complex representations of $\Gamma$, on the spaces $U_{\rho}$ and $U_{\eta}$ say, and let $\psi:U_{\rho} \to U_{\eta}$ be a homomorphism of representations of $\Gamma$. Then for every modular form $f\in\mathcal{M}_{k}(\Gamma,\rho)$, we have $\psi \circ f\in\mathcal{M}_{k}(\Gamma,\eta)$. Moreover, if $g\in\mathcal{M}_{\ell}(\Gamma,\eta)$, then $f \otimes g\in\mathcal{M}_{k+\ell}(\Gamma,\rho\otimes\eta)$. \label{homrep}
\end{lem}
Since a pairing is a homomorphism from a tensor product, the assertions of Lemma \ref{homrep} combine to yield a similar one involving pairings.

There are, philosophically speaking, two types of representations that can show up in Definition \ref{MFdef}. One type of representations concerns the ones that factor through a finite quotient of $\Gamma$, which include finite order characters of $\Gamma$ as a discrete group. Using these one can also extend Definition \ref{MFdef} and similar definitions to non-integral weights (some instances of modular forms of half-integral weights, with such representations, show up in \cite{[Ze1]}, but these were known much earlier). However, from the point of view of the current paper, the resulting modular forms are very close to the original, scalar-valued ones.

The other type of representations arises from reducing to $\Gamma$ an irreducible representation $V_{m}$ of $\operatorname{SL}_{2}(\mathbb{C})$ as in Theorem \ref{irreps}, and representations constructed from them. These were investigated in \cite{[Ze2]} (with some differential properties considered further in \cite{[Ze3]}), where they were shown to be related, among others, to the following objects.
\begin{defn}
Let $\Gamma$ and $k$ be as in Definition \ref{MFdef}, and take an integer $m\geq0$. Then a (scalar-valued) \emph{quasi-modular form of weight $k$ and depth $m$ with respect to $\Gamma$} is a (holomorphic/meromorphic) function $f:\mathcal{H}\to\mathbb{C}$, with a potential growth condition at cusps of $\Gamma$ when they exist, such that there are (holomorphic/meromorphic) functions $f_{r}:\mathcal{H}\to\mathbb{C}$ (with the same growth condition) for all $0 \leq r \leq m$, and with $f_{m}\neq0$, such that for all $\tau\in\mathcal{H}$ and $\gamma\in\Gamma$ we have the equality
\[\textstyle{f(\gamma\tau)=\sum_{r=0}^{m}j(\gamma,\tau)^{k-r}(j_{\gamma}')^{r}f_{r}(\tau)}.\] \label{QMFdef}
\end{defn}
By Proposition 1.2 of \cite{[Ze1]} and the analysis following it, the $f_{r}$'s are unique and well-defined, and thus the depth of a quasi-modular form is as well. The reason we demand $f_{m}\neq0$ in Definition \ref{QMFdef} is then for the depth of $f$ to be exactly $m$ (the vector space property of modular forms extends to quasi-modular forms with depth \emph{at most} $m$). One deduces from Definition \ref{QMFdef} that $f_{0}=f$, and for a non-zero function, modularity is equivalent to quasi-modularity of depth at most 0 (namely depth 0 or the zero function).

The quasi-modular forms from Definition \ref{QMFdef} were shown in \cite{[MR1]} to be related to modular forms that are \emph{nearly holomorphic}, a relation that was expounded upon in the sequel \cite{[MR2]}. The main result of \cite{[Ze2]} connects both objects to modular forms with representations like $V_{m}$. Moreover, \cite{[Ze2]} tensors all such results with representations which factor through a finite quotient of $\Gamma$, thus rendering more generality without adding complexities. All the results of the current paper hold in this more general setting, but we stick to scalar-valued modular forms here for easing the notation.

A standard example of a quasi-modular form is obtained by differentiating a modular form. Indeed, a simple and well-known inductive argument on $m$ shows that if $f\in\mathcal{M}_{k}(\Gamma)$ then the equality \[f^{(m)}(\gamma\tau)=\textstyle{\sum_{r=0}^{m}j(\gamma,\tau)^{k+2m-r}(j_{\gamma}')^{r}\binom{m}{r}\frac{(k+m-1)!}{(k+r-1)!}f^{(m-r)}(\tau)}\] holds for every $\tau\in\mathcal{H}$ and $\gamma\in\Gamma$, where we use, as we shall do henceforth throughout the paper, the factorial quotient notation $\frac{(k+m-1)!}{(k+r-1)!}$ for the product $\prod_{q=r}^{m-1}(k+q)$ for any $k$ (not necessarily an integer such that $k+m-r\geq1$). Using Theorem 2.3 of \cite{[Ze2]} for this quasi-modular form (of weight $k+2m$) we obtain, after replacing $r$ by $m-r$, the following result.
\begin{thm}
Given $f\in\mathcal{M}_{k}(\Gamma)$ and $m\in\mathbb{Z}_{\geq0}$, the expression \[F(\tau):=\sum_{r=0}^{m}\textstyle{\binom{m}{r}\frac{(k+m-1)!}{(k+r-1)!}f^{(r)}(\tau)\binom{\tau}{1}^{r}\binom{1}{0}^{m-r}}= \displaystyle{\sum_{r=0}^{m}}\textstyle{\binom{m}{r}\frac{(k+m-1)!}{(k+r-1)!}f^{(r)}(\tau)v_{\tau}^{r}u^{m-r}}\] lies, as a function of $\tau\in\mathcal{H}$, in $\mathcal{M}_{k+m}(\Gamma,V_{m})$. \label{constVVMF}
\end{thm}
Not every modular form in $\mathcal{M}_{k+m}(\Gamma,V_{m})$ is constructed via Theorem \ref{constVVMF}---for an example arising in our calculations, see Remark \ref{notder} below.
\begin{rmk}
Note that if $k$ is a non-positive integer and $k+m\geq1$, then the depth of $f^{(m)}$ reduces to $m+k-1$, since $f^{(1-k)}$ is again a modular form of weight $2-k$ (by Bol's identity) and $f^{(m)}$ is its derivative of order $m+k-1$. This is also visible in the vanishing of some coefficients in Theorem \ref{constVVMF}. \label{Bol}
\end{rmk}

\smallskip

A classical and non-trivial way of obtaining a modular form from two other modular forms in a bilinear manner is via Rankin--Cohen brackets. They were defined originally in \cite{[C]} by means of \cite{[R2]} (whence the name), and there are several proofs showing that they define a bilinear differential operator on modular forms with values in spaces of modular forms. One fairly recent proof, including uniqueness, is via the relations between derivatives and the Shimura--Maass weight raising operators, as showing up in \cite{[MR1]} (see also \cite{[MR2]}). This proof is presented as the modular case (namely $d=e=0$) in Theorem 1.3 of \cite{[Ze3]} (the issues arising from Bol's identity, as in Remark \ref{Bol}, and interfering with uniqueness there, are also discussed in that reference).

To put this construction into the framework of the current paper, in view of the generalizations to operators involving more modular forms below, we now show how to obtain them via modular forms with representations.
\begin{thm}
Let $f\in\mathcal{M}_{k}(\Gamma)$ and $g\in\mathcal{M}_{\ell}(\Gamma)$, and $m\in\mathbb{Z}_{\geq0}$. Then \[[f,g]_{m}:=\sum_{r=0}^{m}\textstyle{(-1)^{m-r}\binom{m}{r}\frac{(k+m-1)!}{(k+r-1)!}\frac{(\ell+m-1)!}{(\ell+m-r-1)!}f^{(r)}g^{(m-r)}}\] is in $\mathcal{M}_{k+\ell+2m}(\Gamma)$. \label{RCreps}
\end{thm}

\begin{proof}
Theorem \ref{constVVMF} implies that $F(\tau):=\sum_{r=0}^{m}\binom{m}{r}\frac{(k+m-1)!}{(k+r-1)!}f^{(r)}(\tau)v_{\tau}^{r}u^{m-r}$ defines a modular form in $\mathcal{M}_{k+m}(\Gamma,V_{m})$, and similarly we get the modular form $\big[\tau \mapsto G(\tau):=\sum_{t=0}^{m}\binom{m}{t}\frac{(\ell+m-1)!}{(\ell+t-1)!}g^{(t)}(\tau)v_{\tau}^{t}u^{m-t}\big]\in\mathcal{M}_{\ell+m}(\Gamma,V_{m})$. Then Lemma \ref{homrep} (or more precisely its version involving pairings) implies that the function taking $\tau\in\mathcal{H}$ to $\langle F(\tau),G(\tau) \rangle_{m}$ lies in $\mathcal{M}_{k+\ell+2m}(\Gamma,V_{0})=\mathcal{M}_{k+\ell+2m}(\Gamma)$ (since $V_{0}$ is the trivial representation). Evaluating this pairing using Proposition \ref{pairVm} and linearity, only the terms with $r+t=m$ remain, one instance of $\binom{m}{r}$ cancels out, and we get the sign $(-1)^{m-r}$, so that the pairing is indeed $[f,g]_{m}$ as desired. This proves the theorem.
\end{proof}
For yet another proof, see Remark \ref{pimm0}. The fact that the $m$th Rankin--Cohen bracket is $(-1)^{m}$-symmetric is seen, via Theorem \ref{RCreps}, as a consequence of the corresponding property of the pairing on $V_{m}$ mentioned in Remark \ref{parity}.

\begin{rmk}
As the expression from Theorem \ref{RCreps} is polynomial in the weights, with integral coefficients, it is continuous in the $p$-adic topology for every prime $p$, thus extending the construction to the case where $f$ and $g$ are $p$-adic modular forms, with the same formula and symmetry property. \label{pcontRC}
\end{rmk}

\begin{rmk}
It is useful in some situations to consider the representations of the larger group $\operatorname{GL}_{2}(\mathbb{C})$. If $V_{1}$ stands for the standard representation of that group as well (by a small abuse of notation), and $V_{m}$ is the same symmetric power construction, then Theorem \ref{irreps} extends to the statement that the irreducible representations of $\operatorname{GL}_{2}(\mathbb{C})$ are, up to isomorphism, the representations $V_{m}\otimes\det^{j}$ with integers $m\geq0$ and $j\in\mathbb{Z}$. The homogeneity degree of this representation, which is the constant showing up in the action of $I\in\operatorname{gl}_{2}(\mathbb{C})$, is $m+2j$. The dual of $V_{1}$ is then $V_{1}\otimes\det^{-1}$ for the equivariance from Equation \eqref{pairV1} to work, hence for $V_{m}$ it is $V_{m}\otimes\det^{-m}$ and for $V_{m}\otimes\det^{j}$ it becomes $V_{m}\otimes\det^{-m-j}$, to indeed give the dual homogeneity degree $-m-2j$. The pairing on $V_{m}$ from Proposition \ref{pairVm} is, in this setting, with values in the representation $\det^{m}$ (for the homogeneity degree to remain invariant), which is related to the fact that we added $2m$ to the weight in Theorem \ref{RCreps}. \label{GL2reps}
\end{rmk}

\section{Explicit Decompositions of Tensor Products \label{TensProd}}

As we saw in Theorem \ref{RCreps}, the fastest way to obtain operators of the desired sort via representations is by using a pairing, in that case from $V_{m} \times V_{m}$, into $V_{0}$. In some sense, this is equivalent to finding a copy of $V_{0}$ inside the tensor product $V_{m} \otimes V_{m}$, though as we shall soon see, the latter way is computationally more involved.

When looking for operators involving more than two modular forms, we will have to carry out computations considering sub-representations. We begin by recalling the very classical decomposition of the tensor product of two of the irreducible representations given by Theorem \ref{irreps}, which goes back essentially to Clebsch and Gordan in the late 19th century.
\begin{thm}
The tensor product $V_{m} \otimes V_{n}$ decomposes as the direct sum $\bigoplus_{i=0}^{\min\{m,n\}}V_{m+n-2i}$ of irreducible representations of $\operatorname{SL}_{2}(\mathbb{C})$. \label{tpdecom}
\end{thm}
Here are two immediate consequences of Theorem \ref{tpdecom} that will be useful to us later.
\begin{cor}
Every irreducible representation that shows up in the tensor product $V_{m} \otimes V_{n}$ occurs there with multiplicity 1. The trivial representation $V_{0}$ shows up there if and only if $m=n$. \label{V0intp}
\end{cor}
As already noted, the Rankin--Cohen bracket corresponds, from the point of view of Theorem \ref{RCreps} and the relation between the pairing and the appearance of $V_{0}$ inside the tensor product, to the single appearance of $V_{0}$ as a sub-representation of $V_{m} \otimes V_{m}$ but not of a tensor product of two distinct irreducible representations of $\operatorname{SL}_{2}(\mathbb{C})$ (by Corollary \ref{V0intp}). For the tensor product of three representations, we first prove the following result, which also appears in the case $N=3$ in the proof of Theorem 2.4 of \cite{[Ku]}.
\begin{lem}
For three nonnegative integers $m$, $n$, and $s$, the following conditions are equivalent:
\begin{enumerate}[$(i)$]
\item The sum $m+n+s$ is even and the three triangle inequalities $s \leq m+n$, $n \leq m+s$, and $m \leq n+s$ hold.
\item $V_{s}$ appears in the decomposition of $V_{m} \otimes V_{n}$.
\item $V_{n}$ appears in the decomposition of $V_{m} \otimes V_{s}$.
\item $V_{m}$ appears in the decomposition of $V_{n} \otimes V_{s}$.
\item The triple tensor product $V_{m} \otimes V_{n} \otimes V_{s}$ contains a copy of $V_{0}$.
\end{enumerate} \label{repcomp}
\end{lem}

\begin{proof}
Since $(i)$ and $(v)$ are symmetric under interchanging $m$, $n$, and $s$, it suffices to prove their equivalence with $(ii)$, as $(iii)$ and $(iv)$ are obtained by a permutation of the indices. After decomposing $V_{m} \otimes V_{n}$ via Theorem \ref{tpdecom} and using the distributivity of the tensor product over direct sums, we deduce from Corollary \ref{V0intp} the equivalence of $(ii)$ and $(v)$. Next, Theorem \ref{tpdecom} shows that if $(ii)$ holds then $s=m+n-2i$ for $0 \leq i\leq\min\{m,n\}$, so that $m+n+s=2(m+n-i)$ is even, and $s \leq m+n$ since $i\geq0$. The fact that $i\leq\min\{m,n\}$, hence $i \leq m$ and $i \leq n$, implies that $s=m+n-2i$ is bounded from below by both $m-n$ and $n-m$, and we easily deduce the other triangle inequalities, establishing that $(ii)$ implies $(i)$. Conversely, the parity condition in $(i)$ implies that $m+n-s$ is even, so it equals $2i$ for some $i$, and the triangle inequality $s \leq m+n$ gives $i\geq0$. From $n \leq m+s=2m+n-2i$ and $m \leq n+s=2n+m-2i$ we deduce together that $i\leq\min\{m,n\}$ as well, so $(i)$ implies $(ii)$ via Theorem \ref{tpdecom}. This completes the proof of the lemma.
\end{proof}

\begin{defn}
A triple of non-negative integers $m$, $n$, and $s$ satisfying the equivalent conditions from Lemma \ref{repcomp} will be called \emph{representation-compatible}. For the remainder of this section, whenever such a triple shows up, the integer $D$ is the one for which the even number $m+n+s$ equals $2D$. \label{msnrc}
\end{defn}

\begin{rmk}
Assume that $m$, $n$, and $s$ are representation-compatible as in Definition \ref{msnrc}, with the corresponding number $D$. Then the triangle inequalities in Lemma \ref{repcomp} are easily seen to be equivalent to the inequality $D\geq\max\{m,n,s\}$, and one can verify that the map taking $(m,n,s)$ to $(D-m,D-n,D-s)$ is a bijection between representation-compatible triples and arbitrary triples of non-negative integers (in fact, the number $D-s$ is the parameter $i$ such that $s=m+n-2i$ as above, and similarly for $D-n$ and $D-m$). \label{ineqs}
\end{rmk}

Given a representation-compatible triple as in Definition \ref{msnrc}, it is clear from the proof of Lemma \ref{repcomp} that the copy of $V_{0}$ inside $V_{m} \otimes V_{n} \otimes V_{s}$ is unique. Thus it produces a unique (up to scalar multiples) trilinear operator taking three modular forms $f\in\mathcal{M}_{k}(\Gamma)$, $g\in \mathcal{M}_{\ell}(\Gamma)$, and $h\in\mathcal{M}_{p}(\Gamma)$ to a modular form $[f,g,h]_{m,n,s}\in\mathcal{M}_{k+\ell+p+2D}(\Gamma)$, with $2D=m+n+s$ as in Definition \ref{msnrc} (the fact that the weight added to $k+\ell+p$ is $2D$ is tied to the copy of $V_{0}$ being $\det^{D}$ when the representations are extended to $\operatorname{GL}_{2}(\mathbb{C})$ via Remark \ref{GL2reps}---see also Remark \ref{degrees} below).

Now, there are three ways to determine this operator, once we obtained from $f$, $g$, and $h$ the respective modular forms $F\in\mathcal{M}_{k+m}(V_{m})$, $G\in\mathcal{M}_{\ell+n}(V_{n})$, and $H\in\mathcal{M}_{p+s}(V_{s})$, all via Theorem \ref{constVVMF}. One is to find the formula for $V_{0}$ inside the triple tensor product (which is the most computationally involved), another one is to project from the representation $V_{m} \otimes V_{n}$ of $F \otimes G$ onto $V_{s}$ and then take the pairing $\langle\cdot,\cdot\rangle_{s}$ with $H$, and the third one is to embed the representation $V_{s}$ of $H$ into $V_{m} \otimes V_{n}$ and take the pairing of $F \otimes G$ with the result. We carry out the third option, as it is the easiest, but we will also work out the details for the second one since it will be useful for applications in a subsequent paper.

\smallskip

We begin by defining the explicit embedding from the previous paragraph.
\begin{prop}
For $m$, $n$, $s$, and $D$ as in Definition \ref{msnrc}, the linear map $\iota_{m,n}^{s}$ that takes the basis element $v_{\tau}^{c}u^{s-c} \in V_{s}$ for $0 \leq c \leq s$ to the element \[\textstyle{\sum\limits_{j}\!\sum\limits_{r=0}^{D-s}\!(-1)^{D-s-r}\binom{D-s}{r}\binom{D-n}{j}\binom{D-m}{c-j}v_{\tau}^{j+r}u^{m-j-r} \otimes v_{\tau}^{D-s+c-j-r}u^{D-m-c+j+r}\!\big/\!\binom{s}{c}}\] of $V_{m} \otimes V_{n}$ is an $\operatorname{SL}_{2}(\mathbb{C})$-equivariant embedding. \label{embmns}
\end{prop}
Note that the sum on $j$ seems unrestricted, but the non-vanishing of the binomial coefficients does restrict the values of $j$ that may appear. For example, since $j$ and $c-j$ show up in binomial coefficients, we must have $0 \leq j \leq c$. Moreover, we also have the inequalities $j \leq D-n$ and $c-j \leq D-m$, which in some situations can be more restrictive.

For proving Proposition \ref{embmns}, we will need the following technical calculation.
\begin{lem}
For such $m$, $n$, and $D$, and for $c\geq0$, we have \[\textstyle{Y_{\tau}^{c}(u^{D-n} \otimes u^{D-m})=c!\sum_{j}\binom{D-n}{j}\binom{D-m}{c-j}v_{\tau}^{j}u^{D-n-j} \otimes v_{\tau}^{c-j}u^{D-m-c+j}}.\] \label{Yctens}
\end{lem}
\begin{proof}
We prove the assertion by induction on $c$. For $c=0$, the sum restricts $0\leq j\leq c=0$ and the term with $j=0$ equals $u^{D-n} \otimes u^{D-m}$, yielding the result.

Now assume that the claim is true for $c$. Using Equation \eqref{WXYVm} and the Leibniz Rule for $Y_{\tau}$, we get, for every $0 \leq j \leq A$ and $0 \leq i \leq B$, the equality \[Y_{\tau}(v_{\tau}^{j}u^{A-j} \otimes v_{\tau}^{i}u^{B-i})\!=\!(\!A-j)v_{\tau}^{j+1}u^{A-j-1} \otimes v_{\tau}^{i}u^{B-i}+(\!B-i)v_{\tau}^{j}u^{A-j} \otimes v_{\tau}^{i+1}u^{B-i-1}.\] We thus write $Y_{\tau}^{c+1}(u^{D-n} \otimes u^{D-m})$ as $Y_{\tau}[Y_{\tau}^{c}(u^{D-n} \otimes u^{D-m})]$, express the argument of $Y_{\tau}$ as the right hand side by the induction hypothesis, and plug the latter equality, with $A=D-n$, $B=D-m$, and $i=c-j$, into the $j$th summand there, to get that the expression
\begin{align*}
& \textstyle{c!\sum_{j}(D-n-j)\binom{D-n}{j}\binom{D-m}{c-j}(v_{\tau}^{j+1}u^{D-n-j-1} \otimes v_{\tau}^{c-j}u^{D-m-c+j})}+ \\
+ & \textstyle{c!\sum_{j}(D-m-c+j)\binom{D-n}{j}\binom{D-m}{c-j}(v_{\tau}^{j}u^{D-n-j} \otimes v_{\tau}^{c+1-j}u^{D-m-c-1+j})}= \\
= & \textstyle{c!\sum_{j}(j+1)\binom{D-n}{j+1}\binom{D-m}{c-j}(v_{\tau}^{j+1}u^{D-n-j-1} \otimes v_{\tau}^{c-j}u^{D-m-c+j})}+ \\
+ & \textstyle{c!\sum_{j}(c+1-j)\binom{D-n}{j}\binom{D-m}{c+1-j}(v_{\tau}^{j}u^{D-n-j} \otimes v_{\tau}^{c+1-j}u^{D-m-c-1+j})}.
\end{align*}
By replacing $j+1$ with $j$ in the first sum, this expression becomes
\begin{align*}
& \textstyle{c!\sum_{j}j\binom{D-n}{j}\binom{D-m}{c+1-j}(v_{\tau}^{j}u^{D-n-j} \otimes v_{\tau}^{c+1-j}u^{D-m-c-1+j})}+ \\
+ & \textstyle{c!\sum_{j}(c+1-j)\binom{D-n}{j}\binom{D-m}{c+1-j}(v_{\tau}^{j}u^{D-n-j} \otimes v_{\tau}^{c+1-j}u^{D-m-c-1+j})}= \\
= & \textstyle{c!(c+1)\sum_{j}\binom{D-n}{j}\binom{D-m}{c+1-j}(v_{\tau}^{j}u^{D-n-j} \otimes v_{\tau}^{c+1-j}u^{D-m-c-1+j})},
\end{align*}
which is indeed the desired right hand side with $c+1$. This proves the lemma.
\end{proof}

\begin{proof}[Proof of Proposition \ref{embmns}]
For checking the $\operatorname{SL}_{2}(\mathbb{C})$-equivariance of a map, it suffices to consider the action of the Lie algebra $\mathfrak{sl}_{2}(\mathbb{C})$, and work with a basis. Equation \eqref{WXYVm} (with the appropriate index changes) gives the results of applying the elements $W_{\tau}$, $X$, and $Y_{\tau}$ from Definition \ref{bastau} to $v_{\tau}^{c}u^{s-c} \in V_{s}$. We thus have to show that these operators take $\iota_{m,n}^{s}(v_{\tau}^{c}u^{s-c})$ to $(s-2c)\iota_{m,n}^{s}(v_{\tau}^{c}u^{s-c})$, $c\iota_{m,n}^{s}(v_{\tau}^{c-1}u^{s-c+1})$, and $(s-c)\iota_{m,n}^{s}(v_{\tau}^{c+1}u^{s-c-1})$ respectively.

We begin by observing that $\iota_{m,n}^{s}(v_{\tau}^{c}u^{s-c})$ can be rewritten as the product
\begin{align}
& \Big[\textstyle{\sum_{j}\binom{D-n}{j}\binom{D-m}{c-j}(v_{\tau}^{j}u^{D-n-j} \otimes v_{\tau}^{c-j}u^{D-m-c+j})\big/\binom{s}{c}}\Big]\times \label{sumonj} \\ \times & \Big[\textstyle{\sum_{r=0}^{D-s}(-1)^{D-s-r}\binom{D-s}{r}v_{\tau}^{r}u^{D-s-r} \otimes v_{\tau}^{D-s-r}u^{r}}\Big] \nonumber
\end{align}
(where the product of tensors is based, as always, on the linear extension of the formula $(x \otimes y)(z \otimes w)=xz \otimes yw$). Now, the second multiplier is just the binomial expansion of $(v_{\tau} \otimes u-u \otimes v_{\tau})^{D-s}$, whose image under $T\in\{W_{\tau},X,Y_{\tau}\}$ is, by the Leibniz Rule, just $(D-s)(v_{\tau} \otimes u-u \otimes v_{\tau})^{D-s-1}$ times $T(v_{\tau} \otimes u-u \otimes v_{\tau})$. As one easily verifies that the latter expression vanishes for the three choices of $T$, we deduce (the Leibniz Rule again) that applying that operator to our expression for $\iota_{m,n}^{s}(v_{\tau}^{c}u^{s-c})$ amounts to letting it act on the first multiplier only.

To see how this implies our result, we observe that the vector $u^{s} \in V_{s}$ satisfies $W_{\tau}u^{s}=su^{s}$ and $Xu^{s}=0$, and that $V_{s}$ is linearly spanned by $\{Y_{\tau}^{c}u^{s}\}_{c=0}^{s}$ (as $Y_{\tau}^{c}u^{s}=\frac{s!}{(s-c)!}v_{\tau}^{c}u^{s-c}$ for every such $c$). The $c$th vector here is taken by $Y_{\tau}$ to the next one when $c<s$ and to 0 in case $c=s$, and the images of $X$ and $W_{\tau}$, as described via Equation \eqref{WXYVm}, follow directly from the commutation relations from Equation \eqref{commrels}.

At the same time, the vector $u^{D-n} \otimes u^{D-m}$ is also annihilated by $X$ and is an eigenvalue of $W_{\tau}$ with the value $D-n+D-m=s$ (via the Leibniz rule). The same thus holds for $(u^{D-n} \otimes u^{D-m})(v_{\tau} \otimes u-u \otimes v_{\tau})^{D-s}$ as we saw above. Therefore the map taking $Y_{\tau}^{c}u^{s} \in V_{s}$ to $Y_{\tau}^{c}[(u^{D-n} \otimes u^{D-m})(v_{\tau} \otimes u-u \otimes v_{\tau})^{D-s}]$, which lies in $V_{m} \otimes V_{n}$ and also equals $[Y_{\tau}^{c}(u^{D-n} \otimes u^{D-m})](v_{\tau} \otimes u-u \otimes v_{\tau})^{D-s}$ by the previous paragraph, produces an injective equivariant map, once we show that the image of $Y_{\tau}^{s}(u^{D-n} \otimes u^{D-m})(v_{\tau} \otimes u-u \otimes v_{\tau})^{D-s}$ under $Y_{\tau}$ vanishes too.

We now invoke Lemma \ref{Yctens}, which shows that the first multiplier in Equation \eqref{sumonj} equals $Y_{\tau}^{c}(u^{D-n} \otimes u^{D-m})\big/c!\binom{s}{c}$. Therefore it is the image of the element $\frac{(s-c)!}{s!}Y_{\tau}^{c}u^{s}=v_{\tau}^{c}u^{s-c}$ of $V_{s}$ under the map from the previous paragraph, which identifies that map with $\iota_{m,n}^{s}$. The fact that for $c=s$ we have $j \leq D-n$ and $s-j \leq D-m$ so that $j \geq s+m-D=D-n$ implies that $Y_{\tau}^{s}(u^{D-n} \otimes u^{D-m})$ equals $s!v_{\tau}^{D-n} \otimes v_{\tau}^{D-m}$, so that indeed the desired $Y_{\tau}$-image vanishes.

Altogether we established that our map is $\operatorname{SL}_{2}(\mathbb{C})$-equivariant, and it equals $\iota_{m,n}^{s}$. This completes the proof of the proposition.
\end{proof}

\begin{rmk}
The representations $V_{m} \otimes V_{n}$ and $V_{n} \otimes V_{m}$ are canonically isomorphic, and hence one can compare the embedding $\iota_{m,n}^{s}$ from Proposition \ref{embmns} with the image of $\iota_{n,m}^{s}$ under this isomorphism. One easily verifies that replacing $j$ by $c-j$ and $r$ by $D-s-r$ in the proof of this proposition shows that the interchange amounts to multiplication by the sign $(-1)^{D-s}$. Moreover, if $n=m+s=D$, so that only the terms with $j=0$ survive and $\binom{D-m}{c}\big/\binom{s}{c}=1$, then the expression for $\iota_{m,m+s}^{s}(\lambda)$ for $\lambda \in V_{s}$ reduces to $(1\otimes\lambda)(v_{\tau} \otimes u-u \otimes v_{\tau})^{m}$ (and therefore $\iota_{n+s,n}^{s}(\lambda)$ equals $(\lambda\otimes1)(v_{\tau} \otimes u-u \otimes v_{\tau})^{n}$ for such $\lambda$). \label{symiota}
\end{rmk}

\begin{rmk}
The definition of $\iota_{m,n}^{s}$ in Proposition \ref{embmns} depends on the choice of the basis $\{u,v_{\tau}\}$ that we chose for $V_{1}$. One may consider whether the formula for this embedding depends on the basis, namely we take another basis, say $\{\widetilde{u},\widetilde{v}\}$ as in Lemma \ref{altbas}, and replace every $u$ in the expression, both for the domain $V_{s}$ and for the range $V_{m} \otimes V_{n}$, by $\widetilde{u}$, and every $v_{\tau}$ by $\widetilde{v}$, and check how it affects $\iota_{m,n}^{s}$. The answer is that if we divide the formula by $\langle\widetilde{v},\widetilde{u}\rangle_{1}^{D-s}$, namely divide each occurrence of $\widetilde{v}\otimes\widetilde{u}-\widetilde{u}\otimes\widetilde{v}$ by $\langle\widetilde{v},\widetilde{u}\rangle_{1}$, then the result becomes independent of the basis, and thus canonical. This is not visible in Proposition \ref{embmns} itself, since for $\widetilde{u}=u$ and $\widetilde{v}=v_{\tau}$ this pairing equals 1 and can be omitted from the formulae. In particular, the formula from the proposition is independent of $\tau$. \label{indepiota}
\end{rmk}

\smallskip

In order to simplify some summation limits in our formula for the bracket $[f,g,h]_{m,n,s}$, we make the following observation, which in some sense parallels the fact that the binomial coefficient $\binom{m}{r}$ in the usual Rankin--Cohen bracket (as in Theorem \ref{RCreps}) restricts the sum over $r$ to $0 \leq r \leq m$.
\begin{lem}
Take integers $m$, $n$, $s$, $a$, $b$, $c$ and $D$ with $a+b+c=D$ and $m+n+s=2D$. Then there exists some $r$ such that all three binomial coefficients $\binom{D-s}{r}$, $\binom{D-m}{b-r}$, and $\binom{D-n}{m-a-r}$ are non-zero if and only if $(m,n,s)$ is representation-compatible and $0 \leq a \leq m$, $0 \leq b \leq n$, and $0 \leq c \leq s$.
\label{bounds}
\end{lem}

\begin{proof}
The assumption on $r$ is equivalent to the inequalities $0 \leq r \leq D-s$, $0 \leq b-r \leq D-m$, and $0 \leq m-a-r \leq D-n$, which translates to
\begin{equation}
\max\{0,b-D+m,D-s-a\} \leq r\leq\min\{D-s,b,m-a\} \label{maxmin}
\end{equation}
after using the equality $m-D+n-a=D-s-a$ arising from the value of $D=\frac{m+n+s}{2}$. The existence of $r$ is equivalent to the assertion that this range of integers is non-empty, and this is equivalent to each of the three expressions participating in the maximum in Equation \eqref{maxmin} being bounded from above by each of the ones showing up in the minimum. Since both sides involve three integers, we have an $r$ for which the three binomial coefficients do not vanish if and only if the following 9 inequalities, or their equivalent expressions (using $D=a+b+c=\frac{m+n+s}{2}$), hold:
\begin{multicols}{2}
\begin{enumerate}
\item $D-s-a \leq D-s \iff 0 \leq a$
\item $0\leq b$
\item $b-D+m \leq m-a \iff 0\leq c$
\item $0\leq m-a \iff a \leq m$
\item $b-D+m \leq D-s \iff b \leq n$
\item $D-s-a \leq b \iff c\leq s$
\item $0 \leq D-s \iff s \leq D$
\item $b-D+m \leq b \iff m \leq D$
\item $D-s-a \leq m-a \iff n \leq D$
\end{enumerate}
\end{multicols}
In total, the 9 inequalities in question are the asserted ones on $a$, $b$, and $c$, together with the inequality $\max\{m,n,s\}\leq D$, which is equivalent, by Remark \ref{ineqs}, to the representation-compatibility from Definition \ref{msnrc} and Lemma \ref{repcomp}. This completes the proof of the lemma.
\end{proof}

We can now define the operator on modular forms that is associated with a representation-compatible triple.
\begin{thm}
Let $(m,n,s)$ be a representation-compatible triple with sum $2D$ as in Definition \ref{msnrc}, and consider the modular forms $f$, $g$, and $h$ with respect to some group $\Gamma$, of respective weights $k$, $\ell$, and $p$. Given three integers $a$, $b$, and $c$, we define the two expressions \[\textstyle{W_{a,b,c}:=\frac{(k+m-1)!}{(k+a-1)!}\frac{(\ell+n-1)!}{(\ell+b-1)!}\frac{(p+s-1)!}{(p+c-1)!},\ S_{a,b,c}:=\sum_{r}(-1)^{r+c}\binom{D-m}{b-r}\binom{D-n}{m-a-r}\binom{D-s}{r}},\] where in the latter we are summing over those $r$'s for which the binomial coefficients are non-zero. Then the combination \[[f,g,h]_{m,n,s}:=\sum_{a+b+c=D}S_{a,b,c}W_{a,b,c}f^{(a)}g^{(b)}h^{(c)}\] produces a modular form in $\mathcal{M}_{k+\ell+p+m+n+s}(\Gamma)$. \label{tripop}
\end{thm}

\begin{proof}
Theorem \ref{constVVMF} constructs from $f$ a modular form $F\in\mathcal{M}_{k+m}(\Gamma,V_{m})$, using $g$ it produces a modular form $G\in\mathcal{M}_{\ell+n}(\Gamma,V_{n})$, and with $h$ it associates a modular form $H\in\mathcal{M}_{p+s}(\Gamma,V_{s})$. The tensor product of the first two yields, via Lemma \ref{homrep}, a modular form in $\mathcal{M}_{k+\ell+m+n}(\Gamma,V_{m} \otimes V_{n})$ that is given by \[F(\tau) \otimes G(\tau)=\sum_{a=0}^{m}\sum_{b=0}^{n}\textstyle{\binom{m}{a}\binom{n}{b}\frac{(k+m-1)!}{(k+a-1)!}\frac{(\ell+n-1)!}{(\ell+b-1)!}f^{(a)}(\tau) g^{(b)}(\tau)v_{\tau}^{a}u^{m-a} \otimes v_{\tau}^{b}u^{n-b}}.\] Similarly, Proposition \ref{embmns} implies that
\begin{align*}
\iota_{m,n}^{s}\big(H(\tau)\big)=&\sum_{c=0}^{s}\sum_{j}\sum_{r=0}^{D-s}\textstyle{(-1)^{D-s-r}\binom{D-s}{r}\binom{D-n}{j}\binom{D-m}{c-j} \frac{(p+s-1)!}{(p+c-1)!}h^{(c)}(\tau)}\times \\ \times&v_{\tau}^{j+r}u^{m-j-r} \otimes v_{\tau}^{D-s+c-j-r}u^{D-m-c+j+r}
\end{align*}
(with the instances of $\binom{s}{c}$ from Theorem \ref{constVVMF} and Proposition \ref{embmns} canceling out). By Lemma \ref{homrep} again, this defines a modular form in $\mathcal{M}_{p+s}(\Gamma,V_{m} \otimes V_{n})$. Denoting the pairing on $V_{m} \otimes V_{n}$ arising from $\langle\cdot,\cdot\rangle_{m}\otimes\langle\cdot,\cdot\rangle_{n}$ by $\langle\cdot,\cdot\rangle_{m,n}$, it follows from yet another application of Lemma \ref{homrep} that the function defined by $\tau\mapsto\big\langle F(\tau) \otimes G(\tau),\iota_{m,n}^{s}\big(H(\tau)\big) \big\rangle_{m,n}$ lies in $\mathcal{M}_{k+\ell+p+m+n+s}(\Gamma)$.

When evaluating this pairing via Proposition \ref{pairVm}, the part $\langle\cdot,\cdot\rangle_{m}$ restricts the total sum to the summands in which we have $a+j+r=m$ (or equivalently $j=m-a-r$), contributes an additional sign of $(-1)^{m-a}$, and cancels out the binomial coefficient $\binom{m}{a}$. Similarly, the pairing $\langle\cdot,\cdot\rangle_{n}$ imposes the additional restriction $D-s+c-j-r+b=n$, adds the sign $(-1)^{n-b}$, and allows us to cancel $\binom{n}{b}$. Now, the restriction $D-s+c-j-r+b=n$ is equivalent to \[b+c=n+s-D+j+r=D-m+j+r\stackrel{*}{=}D-a \iff a+b+c=D,\] where (*) follows from the condition $j=m-a-r$. The same identity also gives $(D-m)-(c-j)=D-a-r-c=b-r$, so that $\binom{D-m}{c-j}=\binom{D-m}{b-r}$. Now, noting that $m+n+s=2D$ is even and we have $a+b+c=D$, the total sign is \[(-1)^{m-a}(-1)^{n-b}(-1)^{D-s-r}=(-1)^{m+n+s+D-a-b-r}=(-1)^{c+r}.\] Thus, after substituting $j=m-a-r$, we get that $\langle F \otimes G,\iota_{m,n}^{s}(H) \rangle_{m,n}$ equals \[\sum_{\substack{0 \leq a \leq m \\ 0 \leq b \leq n \\ 0 \leq c \leq s \\ a+b+c=D}}\sum_{r=0}^{D-s}\textstyle{(-1)^{c+r}\binom{D-s}{r}\binom{D-n}{m-a-r}\binom{D-m}{b-r} \cdot W_{a,b,c}f^{(a)}g^{(b)}h^{(c)}}.\] As Lemma \ref{bounds} shows that the bounds $0 \leq a \leq m$, $0 \leq b \leq n$, and $0 \leq c \leq s$ are redundant, and the condition $0 \leq r \leq D-s$ is required for the product of binomial coefficients not to vanish, that combination is indeed $S_{a,b,c}$ as desired. This completes the proof of the theorem.
\end{proof}
In fact, one can write the expression given in Theorem \ref{tripop} for any $m$, $n$, and $s$ with even sum $2D$ (for $a+b+c=D$ to make sense). As Lemma \ref{bounds} shows that without representation-compatibility, all the terms simply vanish, it indeed makes sense to define these operators only for representation-compatible triples. The following result identifies and computes those coefficients $S_{a,b,c}$ whose defining sum consists of a single term.
\begin{prop}
When $(m,n,s)$ is a representation-compatible triple with sum $2D$, there exist values of $a$, $b$, and $c$ with sum $D$ for which the expression for $S_{a,b,c}$ from Theorem \ref{tripop} consists of a single element. They are precisely those showing up in the following list.
\begin{enumerate}[$(i)$]
\item If $D=\max\{m,n,s\}$, and $a$, $b$, and $c$ are arbitrary of sum $D$, then $S_{a,b,c}$ consists of a single product of two binomial coefficients, namely \[S_{a,b,c}=\begin{cases} (-1)^{c}\binom{m}{a}\binom{n}{b} & \quad D=s, \\ (-1)^{m+a}\binom{n}{b}\binom{s}{c} & \quad D=m, \\ (-1)^{s+b}\binom{m}{a}\binom{s}{c} & \quad D=n. \end{cases}\]
\item $S_{0,b,c}=(-1)^{b+s}\binom{D-m}{n-b}$ and $S_{m,b,c}=(-1)^{c}\binom{D-m}{b}$.
\item $S_{a,0,c}=(-1)^{c}\binom{D-n}{m-a}$ and $S_{a,n,c}=(-1)^{m+a}\binom{D-n}{a}$.
\item $S_{a,b,0}=(-1)^{m+a}\binom{D-s}{m-a}$ and $S_{a,b,s}=(-1)^{b+s}\binom{D-s}{b}$.
\end{enumerate} \label{singelt}
\end{prop}

\begin{proof}
The sum involves a single value of $r$ if and only if the two bounds in Equation \eqref{maxmin} coincide. This is equivalent, by Lemma \ref{bounds}, to one of the nine inequalities, or their equivalent expressions, which were seen to be $D\geq\max\{m,n,s\}$, $0 \leq a\leq m$, $0 \leq b\leq n$, and $0 \leq c\leq s$, being an equality. It thus remains to verify the resulting values of $S_{a,b,c}$ in these nine cases.

The case $D=s$ implies $D=s=m+n$, and the forced value in Lemma \ref{bounds} is $r=0$. When $D=m$, then both values equal $n+s$, and $r=b$, so $m-a-r=D-a-b=c$. If $D=n$ then both equal $m+s$, and we have $r=m-a$ so $b-r=a+b-m=s-c$. Substituting these proves part $(i)$.

If $b=0$ or $a=m$ then $r=0$ and $\binom{D-s}{r}=1$ (with the sign being $(-1)^{c}$), and when $a=0$ or $b=n$ then $r=D-s$ and again $\binom{D-s}{r}=1$ (while the sign becomes $(-1)^{D-s-c}=(-1)^{a+b+s}$). In these four cases we get, respectively,
\begin{itemize}
\item $\binom{D-m}{b-r}=1$ if $b=0$ since $b=(r=)0$, and $\binom{D-n}{m-a-r}=\binom{D-n}{m-a}$;
\item $\binom{D-n}{m-a-r}=1$ if $a=m$ since $m-a=(r=)0$, and $\binom{D-m}{b-r}=\binom{D-m}{b}$;
\item $\binom{D-n}{m-a-r}=1$ if $a=0$ since $m-a-r=m-(D-s)=D-n$, and $\binom{D-m}{b-r}=\binom{D-m}{b-(D-s)}=\binom{D-m}{n-b}$, and the sign is $(-1)^{b+s}$;
\item $\binom{D-m}{b-r}=1$ if $b=n$ since $b-r=n-(D-s)=D-m$, as well as $\binom{D-n}{m-a-r}=\binom{D-n}{m-a-(D-s)}=\binom{D-n}{a}$ with the sign $(-1)^{a+n+s}=(-1)^{a+m}$.
\end{itemize}
This establishes parts $(ii)$ and $(iii)$. Finally, if $c=0$ then $r=m-a=b-D+m$ and when $c=s$ we get $r=b=D-s-a$, so that $\binom{D-n}{m-a-r}=1$ in both cases (as $m-a-r$ vanishes in the first case and equals $m-D+s=D-n$ in the second one) and $\binom{D-m}{b-r}=1$ as well (the first case gives $b-r=D-m$, and $b-r=0$ in the second one). The remaining coefficient $\binom{D-s}{r}$ equals $\binom{D-s}{m-a}$ in the first case and $\binom{D-s}{a}$ in the second, and the sign is $(-1)^{b-D+m+c}=(-1)^{m+a}$ in the first case and $(-1)^{b+c}=(-1)^{b+s}$ in the second, yielding the two equalities in part $(iv)$ as well. This proves the proposition.
\end{proof}
The terms showing up in Proposition \ref{singelt} for a general triple are the ``boundary value terms'' of the operator from Theorem \ref{tripop}. Part $(i)$ there produces a simpler formula for extremal cases, as illustrated below.
\begin{cor}
For $f$, $g$, and $h$ as always, and for any $m$ and $n$, we have \[[f,g,h]_{m,n,m+n}=\!\!\!\!\!\sum_{a+b+c=m+n}\!\!\!\!\!\textstyle{(-1)^{c}\binom{m}{a}\binom{n}{b}\frac{(k+m-1)!}{(k+a-1)!}\frac{(\ell+n-1)!}{(\ell+b-1)!}\frac{(p+m+n-1)!} {(p+c-1)!}f^{(a)}g^{(b)}h^{(c)}}.\]
\label{exttrip}
\end{cor}
Similar formulae, with only the binomial coefficients, sign, and choice of $D$ changed, can be written for $[f,g,h]_{m,m+s,s}$ and $[f,g,h]_{n+s,n,s}$. In the case when two extremal conditions on $a$, $b$, and $c$ are simultaneously satisfied, parts $(ii)$, $(iii)$, and $(iv)$ of Proposition \ref{singelt} give us the following consequence.
\begin{cor}
If $(m,n,s)$ is a representation-compatible triple, with sum $2D$ as usual, then in the operator from Theorem \ref{tripop}, the terms $f^{(m)}g^{(D-m)}h$, $f^{(m)}gh^{(D-m)}$, $f^{(D-n)}g^{(n)}h$, $fg^{(n)}h^{(D-n)}$, $f^{(D-s)}gh^{(s)}$, and $fg^{(D-s)}h^{(s)}$ show up with respective coefficients $W_{m,D-m,0}$; $(-1)^{D-m}W_{m,0,D-m}$; $(-1)^{D-s}W_{D-n,n,0}$; $(-1)^{m}W_{0,n,D-n}$; $(-1)^{s}W_{D-s,0,s}$; and $(-1)^{D}W_{0,D-s,s}$. \label{extvals}
\end{cor}
The values in Corollary \ref{extvals} are the ``extremal'' or ``corner'' terms of the operator in question. Note that these coefficients are (up to sign) products of weights, and are thus non-zero precisely when the corresponding weights are, an issue which we take up in Remarks \ref{Bolext} and \ref{tripBol} and in Theorem \ref{unique} below.

\smallskip

Recall, as in Remark \ref{parity}, that the Rankin--Cohen bracket $[\cdot,\cdot]_{m}$ is $(-1)^{m}$-symmetric. For the trilinear operators $[\cdot,\cdot,\cdot]_{m,n,s}$ from Theorem \ref{tripop}, the roles of the modular forms are matched with bounds on the order of the derivatives taken (or equivalently with the representations associated via Theorem \ref{constVVMF}), so the question about symmetry may arise only if we permute the indices $m,n,s$ in the same way that we do the modular forms themselves (in the proof of Theorem \ref{RCreps} both $F$ and $G$ had the same representation $V_{m}$, so this issue was not visible in that case). The result is as follows.
\begin{prop}
For $f$, $g$, $h$, $m$, $n$, and $s$ as above we have the equalities
\begin{align*}
& [f,g,h]_{m,n,s}=(-1)^{D-m}[f,h,g]_{m,s,n}=(-1)^{D-s}[g,f,h]_{n,m,s}= \\ = & (-1)^{m}[g,h,f]_{n,s,m}=(-1)^{s}[h,f,g]_{s,m,n}=(-1)^{D}[h,g,f]_{s,n,m}.
\end{align*} \label{symmetry}
\end{prop}

\begin{proof}
To begin, observe that there is a unique copy of $V_{0}$ inside $V_{m} \otimes V_{n} \otimes V_{s}$ and thus there exists a unique equivariant map $V_{m} \otimes V_{n} \otimes V_{s}\to V_{0}$, up to constants. Consequently, the resulting brackets must be constant multiples of one another. To determine the constant, it suffices to check the coefficient of the extremal term $f^{(m)}g^{(D-m)}h$ in the brackets. By Corollary \ref{extvals}, this is, respectively, $W,(-1)^{D-m}W,(-1)^{D-s}W,(-1)^{m}W,(-1)^{s}W,(-1)^DW$, where $W=W_{m,D-m,0}=\frac{(\ell+n-1)!}{(\ell+D-m-1)!}\frac{(p+s-1)!}{(p-1)!}$. This proves the proposition.
\end{proof}
One can compare the coefficients of every $f^{(a)}g^{(b)}h^{(c)}$ in the six expressions from Proposition \ref{symmetry} and get to the asserted result, but our proof is shorter.
\begin{rmk}
Bol's identity can cause some (or even all) of the coefficients of extremal terms to vanish, even if the entire operator does not, which would make the above proof invalid. However, since the map $V_{m} \otimes V_{n} \otimes V_{s} \to V_{0}$ is independent of the weights $k$, $\ell$, and $p$, so are the constants, which we can determine using weights that are not non-positive integers. \label{Bolext}
\end{rmk}
The other extreme case operators $[f,g,h]_{m,m+s,s}$ and $[f,g,h]_{n+s,n,s}$ can either be expressed as in Corollary \ref{exttrip}, or by combining that corollary with Proposition \ref{symmetry}.

Using our previous results, we deduce another pairing with an embedding that gives the same operator.
\begin{cor}
The value at $\tau\in\mathcal{H}$ of $[f,g,h]_{m,n,s}$ can also be given as the pairing $\big\langle\iota_{n,s}^{m}\big(F(\tau)\big),G(\tau) \otimes H(\tau)\big\rangle_{n,s}$. \label{altconst}
\end{cor}

\begin{proof}
The proof of Theorem \ref{tripop} shows that $[f,g,h]_{m,n,s}$ attains at $\tau$ the value of $\big\langle F(\tau) \otimes G(\tau),\iota_{m,n}^{s}\big(H(\tau)\big) \big\rangle_{m,n}$. Therefore the value of $[g,h,f]_{n,s,m}$ is $\big\langle G(\tau) \otimes H(\tau),\iota_{n,s}^{m}\big(F(\tau)\big) \big\rangle_{n,s}$. But Proposition \ref{symmetry} implies that $[g,h,f]_{n,s,m}$ equals $[f,g,h]_{m,n,s}$ times $(-1)^{m}=(-1)^{n+s}$ (since $m+n+s=2D$ is even), and the pairing $\langle\cdot,\cdot\rangle_{n,s}$ is $(-1)^{n+s}$-symmetric. Hence the pairing in question indeed yields $[f,g,h]_{m,n,s}$. This proves the corollary.
\end{proof}
Of course, one can evaluate the pairing from Corollary \ref{altconst} directly as in the proof of Theorem \ref{tripop}, and get the expression $[f,g,h]_{m,n,s}$ after simple binomial substitutions (as in the proof of Proposition \ref{redtrip} below). The signs showing up in front of $[g,f,h]_{n,m,s}$ and $[f,h,g]_{m,s,n}$ in Proposition \ref{symmetry} are in correspondence with Remark \ref{symiota} (using Theorem \ref{tripop} and Corollary \ref{altconst} respectively). In fact, Remark \ref{symiota} and Corollary \ref{altconst} can be used to prove Proposition \ref{symmetry} by connecting the 12 pairings appearing there.

Proposition \ref{symmetry} implies a result closer to the one for standard Rankin--Cohen brackets, where the representation showing up in both $F$ and $G$ was the same and we could consider the symmetries of the operators themselves.
\begin{cor}
The expressions $[f,g,-]_{m,m,2(D-m)}$, $[f,-,g]_{m,2(D-m),m}$, and $[-,f,g]_{2(D-m),m,m}$ are $(-1)^D$-symmetric with respect to interchanging $f$ and $g$. In particular, when $m$ is even the operator $[f,g,h]_{m,m,m}$ is $(-1)^{m/2}$-symmetric with respect to the action of $S_{3}$ on the three modular forms involved. \label{sym3mfs}
\end{cor}

\begin{proof}
The three symmetries follow from Proposition \ref{symmetry} together with the fact that $D$ has the same parity as $D-s$ when $s=2(D-m)$. The last assertion is then established once we note that $D=3m/2$ and thus has the same parity as $m/2$ in this case. This proves the corollary.
\end{proof}
The last assertion of Corollary \ref{sym3mfs} means that $[\cdot,\cdot,\cdot]_{m,m,m}$ is symmetric when $m$ is divisible by 4 and anti-symmetric when $m\equiv2\pmod4$. This generalizes the fact that the operator with $m=n=s=2$, which is closely related to the last formula in Section 2 of \cite{[CvdG]}, is anti-symmetric, due to the copy of $V_{0}$ which lies inside $V_{2} \otimes V_{2} \otimes V_{2}$ being the exterior power $\bigwedge^{3}V_{2}$.

\begin{rmk}
The operators from Theorem \ref{tripop} are also continuous in any $p$-adic topology, thus extend, as in Remark \ref{pcontRC} for the Rankin--Cohen brackets, to $p$-adic modular forms, with all the symmetry properties just described. The linear relations from the next section extend similarly to this setting. \label{contp}
\end{rmk}

\smallskip

We conclude this section with the following remark.
\begin{rmk}
The degree $D$ of $[f,g,h]_{m,n,s}$, as given in the sum of the orders of the derivatives taken in each summand in Theorem \ref{tripop}, as well as the degree $m$ determined in a similar manner in Theorem \ref{RCreps}, is not coincidental. It is visible through the fact that when we express the tensor product from Theorem \ref{tpdecom} using the extension of the representations to $\operatorname{GL}_{2}(\mathbb{C})$ via Remark \ref{GL2reps}, the result becomes $\bigoplus_{0 \leq i\leq\min\{m,n\}}V_{m+n-2i}\otimes\det^{i}$ (thus preserving the homogeneity degree $m+n$ of $V_{m} \otimes V_{n}$). This is also visible in the proof of Proposition \ref{embmns}, as every copy of $v_{\tau} \otimes u-u \otimes v_{\tau}$ corresponds to the representation $\det$ of $\operatorname{GL}_{2}(\mathbb{C})$. Thus the copy of $V_{0}$ inside $V_{m} \otimes V_{m}$, on which the Rankin--Cohen brackets are based via Theorem \ref{RCreps}, is actually $\det^{m}$, and given a representation-compatible triple $(m,n,s)$, with $m+n+s=2D$, the copy of $V_{0}$ lying inside $V_{m} \otimes V_{n} \otimes V_{s}$ via Lemma \ref{repcomp} is, in fact, $\det^{D}$. The fact that these operators add $2m$ (resp. $2D$) to the weight of modularity corresponds to the equivalent presentation of these operators using the Shimura--Maass weight raising operators (as in the proof of Theorem 1.3 of \cite{[Ze3]}), where indeed every application of them raises the weight by 2 and there are $m$ (resp. $D$) such operations in every summand. \label{degrees}
\end{rmk}

\section{Dependence of Neighboring Operators \label{LinDep}}

The proof of Theorem \ref{RCreps} presented the Rankin--Cohen bracket $[f,g]_{m}$ of modular forms $f$ and $g$ as the pairing of the corresponding vector-valued modular forms $F$ and $G$ from Theorem \ref{constVVMF}, with the same representation $V_{m}$. The fact that if $f$ has weight $k$ then $F$ has weight $k+m$ (and similarly $\ell$ and $\ell+m$ for $g$ and $G$) is the reason why $[f,g]_{m}$ has weight $k+\ell+2m$, and it is known to be the only construction of a bilinear differential operator that has this weight.

Let us thus compare with a different construction that produces a modular form of this weight. We can work with the representation $V_{m+1}$, and use $G\in\mathcal{M}_{\ell+m+1}(\Gamma,V_{m+1})$ as in Theorem \ref{constVVMF} with that index. However, from $f$ we construct $F\in\mathcal{M}_{k+m}(\Gamma,V_{m})$ as above, and then multiply by $v_{\tau}$ to get a modular form in $\mathcal{M}_{k+m-1}(\Gamma,V_{m+1})$ (this is the map $i_{m}$ from \cite{[Ze2]}). The pairing $\langle i_{m}F,G \rangle_{m+1}$ thus lies in $\mathcal{M}_{k+\ell+2m}(\Gamma)$, determined explicitly as follows.
\begin{prop}
The modular form thus constructed is $(\ell+m)[f,g]_{m}$. \label{imRC}
\end{prop}

\begin{proof}
The value of $i_{m}F(\tau)$ is $\sum\limits_{r=0}^{m}\binom{m}{r}\frac{(k+m-1)!}{(k+r-1)!}f^{(r)}(\tau)v_{\tau}^{r+1}u^{m-r}$, while $G(\tau)$ here equals $\sum\limits_{t=0}^{m+1}\binom{m+1}{t}\frac{(\ell+m)!}{(\ell+t-1)!}g^{(t)}(\tau)v_{\tau}^{t}u^{m+1-t}$, after replacing $m$ by $m+1$ in Theorem \ref{constVVMF}. Proposition \ref{pairVm} implies that $\langle v_{\tau}^{r+1}u^{m-r},v_{\tau}^{t}u^{m+1-r} \rangle_{m+1}$ equals $(-1)^{t}\delta_{r+1+t,m+1}\big/\binom{m+1}{t}$, so that the unique non-vanishing pairing of a fixed term $\binom{m}{r}\frac{(k+m-1)!}{(k+r-1)!}f^{(r)}(\tau)v_{\tau}^{r+1}u^{m-r}$ of $i_{m}F(\tau)$ with a term of $G(\tau)$ is with the summand of $t=m-r$, equaling $(-1)^{m-r}\binom{m}{r}\frac{(k+m-1)!}{(k+r-1)!}\frac{(\ell+m)!}{(\ell+m-r-1)!}f^{(r)}(\tau)g^{(m-r)}(\tau)$. But this precisely differs by a factor of $(\ell+m)$ from the corresponding term in the expression for $[f,g]_{m}$ from Theorem \ref{RCreps}. This proves the proposition.
\end{proof}
When carrying out this modification to the construction of $G$ rather than $F$, the fact that the $m$th Rankin--Cohen bracket is $(-1)^{m}$ symmetric but the $V_{m+1}$-pairing is $(-1)^{m+1}$-symmetric implies, via Proposition \ref{imRC}, that doing so would produce $-(k+m)[f,g]_{m}$. With three modular forms this type of interchange is more complicated---see Remark \ref{ionGH} below.

Recall from Remark \ref{Bol} that when $k$ is an integer satisfying $1-m \leq k\leq0$ (so in particular $m\geq1$), the derivative $f^{(1-k)}$ is modular (rather than quasi-modular) of weight $2-k\geq2$. Given a non-negative integer $n$, we will, by abuse of notation, write $i_{n}^{2}$ for $i_{n+1} \circ i_{n}:V_{n} \to V_{n+2}$, and similarly inductively define $i_{n}^{t+1}=i_{n+t}\circ i_{n}^{t}:V_{n}\to V_{n+t+1}$ for $t\geq2$. The relations between the constructions associated with $f^{(m)}$ as a derivative of $f$ as opposed to being a derivative of $f^{(1-k)}$ are as follows.
\begin{lem}
Let $\widetilde{F}\in\mathcal{M}_{m+1}(\Gamma,V_{m+k-1})$ be the modular form associated with $f^{(1-k)}$ via Theorem \ref{constVVMF}. Then the modular form $F\in\mathcal{M}_{k+m}(\Gamma,V_{m})$ that is associated to $f$ equals $i_{m+k-1}^{1-k}\widetilde{F}$. \label{iBol}
\end{lem}

\begin{proof}
The coefficient in front of $v_{\tau}^{r}u^{m-r}$ in $F$ is $\binom{m}{r}\frac{(k+m-1)!}{(k+r-1)!}f^{(r)}(\tau)$, and we can expand the quotient of factorials as $\prod_{j=r}^{m-1}(k+j)$. When $r\leq-k$ there is a multiplier 0 from $j=-k$, and therefore only terms with $r\geq1-k\,(\geq1)$ survive. Assuming this to be the case, we note that $\binom{m}{r}\frac{(k+m-1)!}{(k+r-1)!}$ equals $\binom{k+m-1}{k+r-1}\frac{m!}{r!}$. At the same time, $f^{(1-k)}$ has weight $2-k$, and so the coefficient in front of $v_{\tau}^{r-(1-k)}u^{m-r}$ in $\widetilde{F}$, for $1-k \leq r \leq m$, is given by \[\textstyle{\binom{m+k-1}{r+k-1}\frac{[(2-k)+(m+k-1)-1]!}{[(2-k)+(r+k-1)-1]!}(f^{(1-k)})^{(r+k-1)}=\binom{m+k-1}{r+k-1}\frac{m!}{r!}f^{(r)}}.\]
By applying $i_{m+k-1}^{1-k}$ (i.e., multiplying by $v_{\tau}^{1-k}$) and summing over $1-k \leq r \leq m$, we thus indeed obtain $F$, as desired. This completes the proof of the lemma.
\end{proof}

\begin{cor}
For $m$, $f$, and $k$ as above, and a modular form $g\in\mathcal{M}_{\ell}(\Gamma)$, we have the equality $[f,g]_{m}=\frac{(\ell+m-1)!}{(\ell+m+k-2)!}[f^{(1-k)},g]_{m+k-1}$. \label{RCBol}
\end{cor}

\begin{proof}
Lemma \ref{iBol} and the proof of Theorem \ref{RCreps} imply that the value of $[f,g]_{m}$ at $\tau\in\mathcal{H}$ equals $\langle F(\tau),G(\tau) \rangle_{m}=\langle i_{m+k-1}^{1-k}\widetilde{F}(\tau),G(\tau) \rangle_{m}$, where $F$ and $G$ are related to $f$ and $g$ via Theorem \ref{constVVMF} (and are $V_{m}$-valued), and $\widetilde{F}$ is as in Lemma \ref{iBol}. Applying Proposition \ref{imRC} $(1-k)$-many times, we deduce that $[f,g]_{m}$ equals \[\textstyle{\big[\prod_{j=1}^{1-k}(\ell+m-j)\big]\cdot[f^{(1-k)},g]_{m+k-1}=\frac{(\ell+m-1)!}{(\ell+m+k-2)!}[f^{(1-k)},g]_{m+k-1}},\] yielding the desired result. This proves the corollary.
\end{proof}
In fact, Corollary \ref{RCBol} can be proved directly via the formula from Theorem \ref{RCreps}, but Lemma \ref{iBol} provides the more conceptual reason for this result.
\begin{rmk}
Similarly, when $\ell$ is an integer between $1-m$ and 0 the expression for $[f,g]_{m}$ equals $(-1)^{1-\ell}\frac{(k+m-1)!}{(k+m+\ell-2)!}[f,g^{(1-\ell)}]_{m+\ell-1}$. When $k$ and $\ell$ are both integers in the range $[1-m,0]$, combining both assertions (and noting how the weight and the index change after one application) we can express $[f,g]_{m}$ as
\begin{align*}
& (-1)^{1-\ell}\tfrac{(\ell+m-1)!}{(\ell+m+k-2)!}\cdot\tfrac{m!}{(m+\ell-1)!}[f^{(1-k)},g^{(1-\ell)}]_{m+k+\ell-2}= \\ = & (-1)^{1-\ell}\tfrac{m!}{(m+k+\ell-2)!}[f^{(1-k)},g^{(1-\ell)}]_{m+k+\ell-2},
\end{align*}
when $m+k+\ell-2\geq0$. If $m+k+\ell-2<0$, then the latter expression has a factor of 0 in the numerator and thus in fact $[f,g]_{m}=0$. Note that the non-zero expressions are precisely those in which the case $d=e=0$ in Theorem 1.3 of \cite{[Ze3]} produces a unique expression (in correspondence with part $(i)$ of Theorem \ref{unique} below). For weights $k$ and $\ell$ for which $[f,g]_{m}=0$ for every $f$ and $g$ of the corresponding weights, the same theorem produces two linearly independent expressions---see Remarks \ref{notunique} and \ref{BolandRC} below. \label{BolG}
\end{rmk}

\smallskip

In order to discuss the linear dependence of the trilinear operators, we make the following definition (note the new definition of $D$)
\begin{defn}
Consider a triple $(m,n,s)$ with $m+n+s=2D+1$, and assume that $(m-1,n,s)$, $(m,n-1,s)$, and $(m,n,s-1)$ are all representation-compatible. Given modular forms $f$, $g$, and $h$ of respective weights $k$, $\ell$, and $p$, we call the corresponding expressions $[f,g,h]_{m-1,n,s}$, $[f,g,h]_{m,n-1,s}$, and $[f,g,h]_{m,n,s-1}$ from Theorem \ref{tripop} \emph{neighboring}. \label{neighbor}
\end{defn}

We first show that a triple of neighboring operators, as in Definition \ref{neighbor}, is linearly dependent.
\begin{prop}
For $m$, $n$, $s$, $f$, $g$, $h$, $k$, $\ell$, and $p$ as above, presuming that the three triples from the previous paragraph are representation-compatible, we have the equality \[(\ell+n-1)[f,g,h]_{m,n-1,s}=(p+s-1)[f,g,h]_{m,n,s-1}+(k+m-1)[f,g,h]_{m-1,n,s}.\] The space spanned by these neighboring operators has dimension 2. \label{opdep}
\end{prop}
\begin{proof}
We substitute the expressions from Theorem \ref{tripop} for the images of $f$, $g$, and $h$ under the three operators. For each $f^{(a)}g^{(b)}h^{(c)}$ with $a+b+c=D$ (where $m+n+s=2D+1$ as in Definition \ref{neighbor}), we will calculate its coefficient in each of the neighboring operators. Note that in each case the coefficient is a product $S_{a,b,c}W_{a,b,c}$, but these depend on the operator. To distinguish among them, we let $S_{a,b,c}^{m}$ and $W_{a,b,c}^{m}$ refer to the expressions from $[f,g,h]_{m-1,n,s}$, and similarly for the other two expressions.

First, we note that the $W_{a,b,c}$'s satisfy the equalities
\begin{align*}
& (k+m-1)W_{a,b,c}^{m}=(\ell+n-1)W_{a,b,c}^{n}=(p+s-1)W_{a,b,c}^{s}= \\
= & \tfrac{(k+m-1)!}{(k+a-1)!}\tfrac{(\ell+n-1)!}{(\ell+b-1)!}\tfrac{(p+s-1)!}{(p+c-1)!}\qquad\mathrm{for\ any\ such\ }a,\ b,\mathrm{\ and\ }c.
\end{align*}
We also have $\binom{D-n+1}{m-a-r}=\binom{D-n}{m-a-r}+\binom{D-n}{m-a-r-1}$, $\binom{D-m}{b-r}=\binom{D-m+1}{b-r}-\binom{D-m}{b-r-1}$, and $\binom{D-s}{r}=\binom{D-s+1}{r}-\binom{D-s}{r-1}$ via Pascal's identity. Cross-multiplying and summing over $r$ (together with some additional factors), we obtain
\begin{align*}
S_{a,b,c}^{n} & =\textstyle{\sum_{r}(-1)^{r+c}\binom{D-s}{r}\binom{D-m}{b-r}\binom{D-n+1}{m-a-r}} \\ & =\textstyle{\sum_{r}(-1)^{r+c}\big[\binom{D-s+1}{r}-\binom{D-s}{r-1}\big]\binom{D-m}{b-r}\binom{D-n}{m-a-r}}+ \\ & +\textstyle{\sum_{r}(-1)^{r+c}\binom{D-s}{r}\big[\binom{D-m+1}{b-r}-\binom{D-m}{b-r-1}\big]\binom{D-n}{m-a-r-1}}= \\ & =\textstyle{S_{a,b,c}^{s}+S_{a,b,c}^{m}-\sum_{r}(-1)^{r+c}\binom{D-s}{r-1}\binom{D-m}{b-r}\binom{D-n}{m-a-r}}- \\ & \qquad\qquad\qquad\quad-\textstyle{\sum_{r}(-1)^{r+c}\binom{D-s}{r}\binom{D-m}{b-r-1}\binom{D-n}{m-a-r-1}}=S_{a,b,c}^{s}+S_{a,b,c}^{m},
\end{align*}
where the last identity holds because replacing $r+1$ by $r$ in the second sum and noting the signs shows that the two sums over $r$ cancel. Combining the two identities yields
\begin{align*}
(\ell+n-1)W_{a,b,c}^{n}S_{a,b,c}^{n} & =(\ell+n-1)W_{a,b,c}^{n}(S_{a,b,c}^{s}+S_{a,b,c}^{m})= \\ & =(p+s-1)W_{a,b,c}^{s}S_{a,b,c}^{s}+(k+m-1)W_{a,b,c}^{m}S_{a,b,c}^{m},
\end{align*}
which proves our desired equality.

The assertion on the dimension is established once one verifies that any two of the corresponding operators are linearly independent (as, for example, $[f,g,h]_{m,n,s-1}$ contains non-zero terms involving the derivative $g^{(n)}$ by Corollary \ref{extvals}, while $[f,g,h]_{m,n-1,s}$ does not). This proves the proposition.
\end{proof}

\smallskip

In order to obtain an analogue of Proposition \ref{imRC}, we assume that $(m+1,n,s)$ is representation-compatible, of sum $2D+2$. Then we can form the usual $F$, $G$, and $H$, embed $F$ into $V_{m+1}$ via $i_{m}$, and produce an operator based on the construction showing up in Corollary \ref{altconst}. Since $i_{m}F$ has weight $k+m-1$, this produces a modular form of weight $k+\ell+p+m+n+s-1$
($=k+\ell+p+2D$), in which the orders of the derivatives of $f$, $g$, and $h$ are bounded by $m$, $n$, and $s$ respectively. These bounds suggest that the output should lie in the span of the three neighboring operators
\[[f,g,h]_{m,n-1,s},\qquad [f,g,h]_{m,n,s-1},\qquad [f,g,h]_{m-1,n,s}.\]
Proposition \ref{opdep} shows this span is two-dimensional, so the resulting expression is not unique; we give all three formulae that involve only two of the operators. Moreover, the three operators above exist only if the triples involved are representation-compatible. We will first assume that they are, and see Remark \ref{notallrc} below about what may happen otherwise.
\begin{prop}
The pairing $\big\langle\iota_{n,s}^{m+1}\big(i_{m}F(\tau)\big),G(\tau) \otimes H(\tau)\big\rangle_{n,s}$ yields the value at $\tau\in\mathcal{H}$ of the modular form \[\tfrac{D+1-s}{m+1}(\ell+n-1)[f,g,h]_{m,n-1,s}+\tfrac{D+1-n}{m+1}(p+s-1)[f,g,h]_{m,n,s-1}.\] \label{redtrip}
\end{prop}
Substituting $m+n+s=2D+1$ into Proposition \ref{opdep}, we may also rewrite the formula above as the linear combination
\begin{align}
(p+s-1)[f,g,h]_{m,n,s-1}&+\tfrac{D+1-s}{m+1}(k+m-1)[f,g,h]_{m-1,n,s}= \nonumber \\
=(\ell+n-1)[f,g,h]_{m,n-1,s}&-\tfrac{D+1-n}{m+1}(k+m-1)[f,g,h]_{m-1,n,s}. \label{altexp}
\end{align}

\begin{proof}
First, $i_{m}F(\tau)$ equals $\sum_{a=0}^{m}\binom{m}{a}\frac{(k+m-1)!}{(k+a-1)!}f^{(a)}(\tau)v_{\tau}^{a+1}u^{m-a}$. Proposition \ref{embmns} and Lemma \ref{Yctens} show that the $\iota_{n,s}^{m+1}$-image of $v_{\tau}^{a+1}u^{m-a}$ is \[Y_{\tau}^{a+1}(u^{D+1-s} \otimes u^{D+1-n})(v_{\tau} \otimes u-u \otimes v_{\tau})^{D-m}\textstyle{\big/(a+1)!\binom{m+1}{a+1}}.\] We set $C_{a}=Y_{\tau}^{a}(u^{D+1-s} \otimes u^{D+1-n})(v_{\tau} \otimes u-u \otimes v_{\tau})^{D-m}$, using which we expand \[\iota_{n,s}^{m+1}(i_{m}F(\tau))=\textstyle{\frac{1}{m+1}\sum_{a=0}^{m}\frac{1}{a!}\frac{(k+m-1)!}{(k+a-1)!}f^{(a)}(\tau)C_{a+1}}.\]
The pairing with $G(\tau)\otimes H(\tau)$ then equals \[\textstyle{\frac{1}{m+1}\sum_{a,b,c}W_{a,b,c}f^{(a)}g^{(b)}h^{(c)}\big\langle \frac{1}{a!}C_{a+1},\binom{n}{b}\binom{s}{c}v_{\tau}^{b}u^{n-b} \otimes v_{\tau}^{c}u^{s-c}\big\rangle_{n,s}}.\]

In order to compute the latter pairing, expand the definition of $C_{a+1}$ via Lemma \ref{Yctens} and the proof of Proposition \ref{embmns} to get that $C_{a+1}/a!$ equals
\begin{align*}
(a+1)\textstyle{\big[\sum_{j}\binom{D+1-s}{j}\binom{D+1-n}{a+1-j}v_{\tau}^{j}u^{D+1-s-j} \otimes v_{\tau}^{a+1-j}u^{D-n-a+j}\big]}\times \\
\times\textstyle{\big[\sum_{r}(-1)^{D-m-r}\binom{D-m}{r}v_{\tau}^{r}u^{D-m-r} \otimes v_{\tau}^{D-m-r}u^{r}\big]}.
\end{align*}
By multiplying, the coefficient of $v_{\tau}^{r+j}u^{n-r-j} \otimes v_{\tau}^{D-m-r+a-j+1}u^{D-n-a+r+j}$ becomes $(-1)^{D-m-r}(a+1)\binom{D+1-s}{j}\binom{D+1-n}{a+1-j}\binom{D-m}{r}$. The pairing of that vector with $\binom{n}{b}\binom{s}{c}v_{\tau}^{b}u^{n-b} \otimes v_{\tau}^{c}u^{s-c}$ is non-zero when the equalities $r+j+b=n$ and $D-m-r+a-j+1+c=s$ hold simultaneously. These are equivalent to \[n-b=r+j=D-m-s+a+c+1=n-D+a+c.\] and therefore to $r+j=n-b$ and $a+b+c=D$. In this case, we write the pairing with $\binom{n}{b}\binom{s}{c}v_{\tau}^{b}u^{n-b} \otimes v_{\tau}^{c}u^{s-c}$ using the variable $q=b-(D-m-r)=D+1-s-j$, and after simplifying via $D=a+b+c=\frac{m+n+s-1}{2}$ we get \[(-1)^{q+c}(a+1)\textstyle{\binom{D+1-s}{q}\binom{D-m}{b-q}\binom{D+1-n}{m-a-q}=:X_{a,b,c,q}}.\] In total, we obtain the equality \[\langle\iota_{n,s}^{m+1}(i_{m}F(\tau)),G(\tau)\otimes H(\tau)\rangle=\frac{1}{m+1}\sum_{a+b+c=D}\sum_{q}X_{a,b,c,q}W_{a,b,c}f^{(a)}g^{(b)}h^{(c)}.\]

We now recall that $W_{a,b,c}=(\ell+n-1)W_{a,b,c}^{n}=(p+s-1)W_{a,b,c}^{s}$ as in the proof of Proposition \ref{opdep}. It thus remains to express $\sum_{q}X_{a,b,c,q}$ in terms of $S_{a,b,c}^{n}$ and $S_{a,b,c}^{s}$. We write $a+1=(D+1-s-q)+(a+D+1-m-n+q)$ and note that $(D+1-s-q)\binom{D+1-s}{q}=(D+1-s)\binom{D-s}{q}$ using the first summand, while $(a+D+1-m-n+q)\binom{D+1-n}{m-a-q}=(D+1-n)\binom{D-n}{m-a-q}$ is obtained from the second one. But then summing over $q$ in the terms from the first part yields $D+1-s$ times $\sum_{q}(-1)^{q+c}\binom{D-s}{q}\binom{D-m}{b-q}\binom{D-n+1}{m-a-q}=S_{a,b,c}^{n}$, while those from the second part produce $\sum_{q}(-1)^{q+c}\binom{D-s+1}{q}\binom{D-m}{b-q}\binom{D-n}{m-a-q}=S_{a,b,c}^{s}$ (both following from the expressions appearing in Theorem \ref{tripop}, with the corresponding parameters). Recalling the coefficients and the formula from Theorem \ref{tripop}, this combines to the desired result. This completes the proof of the proposition.
\end{proof}
Note that if some of the weights $k$, $\ell$, and $p$ are non-positive integers then the operators and relations in Propositions \ref{opdep} and \ref{redtrip} may vanish---see Remark \ref{tripBol} below for a more general discussion of such cases.
\begin{rmk}
Propositions \ref{opdep} and \ref{redtrip}, as phrased, assume that all the triples showing up in them are representation-compatible. Assuming that this is the case for $(m-1,n,s)$, we get via Remark \ref{ineqs} that $D\geq\max\{m-1,n,s\}$. When $D \geq m$, it is clear via the same remark that the other two triples are representation-compatible, so that the remaining case is where $D=m-1$ and thus $n+s=m-1$ as well (since $n+s+m-1=2D$). Then Proposition \ref{opdep} no longer holds (the left hand side vanishes while the second term on the right hand side does not), and indeed the proof involves Pascal's identity with the numerators $D+1-m=0$ and $D-m=-1$, which no longer holds. Since $(m+1,n,s)$ is not representation-compatible in this situation, Proposition \ref{redtrip} then compares a vanishing pairing with two vanishing operators, hence is still valid (though the two alternative expressions from Equation \eqref{altexp} do not vanish and are thus no longer viable). Two similar settings in which Proposition \ref{opdep} does not hold are when either $D=n-1=m+s$ or $D=s-1=m+n$. In the two latter settings, the pairing from Proposition \ref{redtrip} exists and yields the correct results for $\big\langle\iota_{n,s}^{m+1}\big(i_{m}F(\tau)\big),G(\tau) \otimes H(\tau)\big\rangle_{n,s}$, which are $(\ell+D)[f,g,h]_{m,n-1,s}$ and $(p+D)[f,g,h]_{m,n,s-1}$ respectively. In these cases, exactly one of the two expressions from Equation \eqref{altexp} is valid and yields the same formula as above. Finally, as representation-compatibility forces non-negativity, the case when one of $m$, $n$, or $s$ vanishes is contained in one of the aforementioned settings. \label{notallrc}
\end{rmk}

\begin{rmk}
If all three triples are representation-compatible, then so are $(m+1,n,s),(m,n+1,s),(m,n,s+1)$. Consequently, one can apply the same construction with the operation carried out on $G$ with the triple $(m,n+1,s)$, or on $H$ with $(m,n,s+1)$. Assume that all three triples are representation-compatible with sum $2D$ as before, and apply Proposition \ref{symmetry} for interchanging $f$ with $g$ or with $h$. Then Proposition \ref{redtrip}, combined with Remark \ref{symiota} and Corollary \ref{altconst}, shows that doing this process with $G$, i.e., computing the pairing $\langle\iota_{n+1,s}^{m}(F(\tau)),i_{n}G(\tau)\otimes H(\tau)\rangle_{n+1,s}$
produces
\begin{align*}
\tfrac{D+1-m}{n+1}(p+s-1)[f,g,h]_{m,n,s-1} & -\tfrac{D+1-s}{n+1}(k+m-1)[f,g,h]_{m-1,n,s}= \\ =(p+s-1)[f,g,h]_{m,n,s-1} & -\tfrac{D+1-s}{n+1}(\ell+n-1)[f,g,h]_{m,n-1,s}= \\ =\tfrac{D+1-m}{n+1}(\ell+n-1)[f,g,h]_{m,n-1,s} & -(k+m-1)[f,g,h]_{m-1,n,s}.
\end{align*}
Similarly, computing $\langle\iota_{n,s+1}^{m}(F(\tau)),G(\tau)\otimes i_{s}H(\tau)\rangle_{n,s+1}$ gives
\begin{align*}
-\tfrac{D+1-m}{s+1}(\ell+n-1)[f,g,h]_{m,n-1,s} & -\tfrac{D+1-n}{s+1}(k+m-1)[f,g,h]_{m-1,n,s}= \\
=-(k+m-1)[f,g,h]_{m-1,n,s} & -\tfrac{D+1-m}{s+1}(p+s-1)[f,g,h]_{m,n,s-1}= \\ =\tfrac{D+1-n}{s+1}(p+s-1)[f,g,h]_{m,n,s-1} & -(\ell+n-1)[f,g,h]_{m,n-1,s}.
\end{align*}
As in Remark \ref{notallrc}, if $D=\max\{m-1,n-1,s-1\}$, then the first expression for all three pairings remains valid (though may vanish), and perhaps some of the others as well, but not all. \label{ionGH}
\end{rmk}

\smallskip

We saw in Proposition \ref{opdep} that when the bounds $m$, $n$, and $s$ on the orders of the derivatives sum to $2D+1$, the three corresponding neighboring operators of degree $D$ from Definition \ref{neighbor} span, under the assumption of representation-compatibility of all of them, a space of dimension 2. On the other hand, Remark \ref{notallrc} shows that if one neighboring triple is representation-compatible while another is not, then only one of the corresponding operators is non-zero.

Next, we consider the situation where $m+n+s=2D+2$, and we assume that $D\geq\max\{m-2,n-2,s-2\}$ so that at least one of the lesser triples of sum $2D$ is representation-compatible, via Remark \ref{ineqs}.
\begin{prop}
If $D\geq\max\{m,n,s\}$ then the six triples $(\tilde{m},\tilde{n},\tilde{s})$ with $\tilde{m} \leq m$, $\tilde{n} \leq n$, $\tilde{s} \leq s$, and $\tilde{m}+\tilde{n}+\tilde{s}=2D$ are representation-compatible, and the corresponding operators span a 3-dimensional space. In the case where $D=\max\{m-1,n-1,s-1\}$ and $\min\{m,n,s\}\geq1$, exactly three of the triples are representation-compatible, and the space spanned by the operators has dimension 2. Finally, when $D=\max\{m-2,n-2,s-2\}$ there is one non-zero operator arising from a unique representation-compatible triple. \label{sum2D+2}
\end{prop}
The case of $m=n=s=2$, hence also $D=2$, in Proposition \ref{sum2D+2} is related to the discussion about linear dependence in \cite{[KZ]}.
\begin{proof}
We apply Proposition \ref{opdep} three times, once with the parameter triplet $(m-1,n,s)$, then with $(m,n-1,s)$, and finally with $(m,n,s-1)$. This shows that $[f,g,h]_{m-2,n,s}$, $[f,g,h]_{m,n-2,s}$, and $[f,g,h]_{m,n,s-2}$ are all expressible in terms of $[f,g,h]_{m-1,n-1,s}$, $[f,g,h]_{m-1,n,s-1}$, and $[f,g,h]_{m,n-1,s-1}$. The latter three operators are linearly independent, by noting that the first is the unique among them with a non-zero term containing $h^{(s)}$, the second is the unique one with $g^{(n)}$, and the third has $f^{(m)}$, thus proving the first assertion.

Now suppose that $D=\max\{m-1,n-1,s-1\}$, and without loss of generality we can take $D=m-1$. Then we get $m=n+s$ and so the three triples containing $m$ are not representation-compatible (Remark \ref{ineqs} again). Moreover, $n=D+1-s\leq D$ and $s=D+1-n\leq D$ (since $\min\{m,n,s\}\geq1$), so the non-zero operators arise from Proposition \ref{opdep} applied to the parameters $(m-1,n,s)$, and the assertion follows. Finally, if $D=\max\{m-2,n-2,s-2\}$, then without loss of generality $D=m-2$, so that $n+s=m-2=D$ and the unique representation-compatible triple is $(m-2,n,s)$. Consequently, the only non-zero operator is $[f,g,h]_{m-2,n,s}$ as desired. This proves the proposition.
\end{proof}

\begin{rmk}
We comment about the assumption that $\min\{m,n,s\}\geq1$ in the second case of Proposition \ref{sum2D+2}. Without it, that minimum is 0, and the only triples involving 0, summing to $2D+2$, and with $D\geq\max\{m-2,n-2,s-2\}$ are $(0,D+1,D+1)$ and $(0,D,D+2)$ (and their permutations). In the latter case we have $D=\max\{m-2,n-2,s-2\}$, and the third case of Proposition \ref{sum2D+2} applies, with the triple $(0,D,D)$. The former case is with $D=\max\{m-1,n-1,s-1\}$, but we again get the single representation-compatible triple $(0,D,D)$, giving a corresponding unique non-zero operator. This is why the positivity assumption is needed for the second case there to hold as stated. \label{2D+2low}
\end{rmk}

\smallskip

We combine some of the data we have gathered with the following remark.
\begin{rmk}
In the setting of Proposition \ref{opdep}, with $m+n+s=2D+1$ and $D\geq\max\{m,n,s\}$, it is not hard to verify that the representation $V_{1}$ appears within the triple tensor product $V_{m} \otimes V_{n} \otimes V_{s}$ with multiplicity 2. However, when $D=\max\{m-1,n-1,s-1\}$ as in Remark \ref{notallrc}, it shows up there with multiplicity 1, both cases in correspondence with the dimension of the space of operators arising from triples that are pointwise bounded by $(m,n,s)$ and have sum $2D$. Similarly, if we assume that $m+n+s=2D+2$, then one checks that the multiplicity with which $V_{2}$ lies inside $V_{m} \otimes V_{n} \otimes V_{s}$ is 3 if $D\geq\max\{m,n,s\}$, it is 2 when $D=\max\{m-1,n-1,s-1\}$ and none of $m$, $n$, and $s$ vanish, and it equals 1 if either $D=\max\{m-2,n-2,s-2\}$ or $D=\max\{m-1,n-1,s-1\}$ and $\min\{m,n,s\}=0$. This is in correspondence with the dimensions arising from Proposition \ref{sum2D+2} and Remark \ref{2D+2low}. \label{V1V2mult}
\end{rmk}
In order to continue the pattern arising from Remark \ref{V1V2mult}, together with $V_{0}$ appearing with multiplicity 1 inside $V_{\tilde{m}} \otimes V_{\tilde{n}} \otimes V_{\tilde{s}}$ when a triple $(\tilde{m},\tilde{n},\tilde{s})$ is representation-compatible (as in Lemma \ref{repcomp}), we make the following definition.
\begin{defn}
Let $m$, $n$, $s$, and $r$ be non-negative integers whose sum is even, and for which $r \leq m+n+s$, and write $m+n+s=2D+r$ for some non-negative integer $D$. We set \[E:=\min\big\{m,n,s,r,\tfrac{m+n+s-r}{2},\tfrac{m+n-s+r}{2},\tfrac{m-n+s+r}{2},\tfrac{n-m+s+r}{2}\big\},\] as well as $\widetilde{E}:=\max\{E,-1\}$. \label{Edef}
\end{defn}
Note that the parity and inequality in Definition \ref{Edef} indeed imply that $D$ is a non-negative integer, which also satisfies $D \geq E$ since $D=\frac{m+n+s-r}{2}$. In order to better understand this parameter, we shall use the following lemma.
\begin{lem}
The value of $E$, among the 8 numbers in its defining set, is determined by the inequality relations between $m$, $n$, $s$, and $D$. Moreover, in each case, assuming that $0\leq\tilde{m}\leq\min\{m,D\}$, $0\leq\tilde{n}\leq\min\{n,D\}$, and $0\leq\tilde{s}\leq\min\{s,D\}$ sum to $2D$, we get the following bounds.
\begin{enumerate}[$(i)$]
\item If $D\leq\min\{m,n,s\}$, then $E=D=\frac{m+n+s-r}{2}$ and we get the bounds $0\leq\tilde{m} \leq D$, $0\leq\tilde{n} \leq D$, and $0\leq\tilde{s} \leq D$.
\item When $x \leq D\leq\min\{y,z\}$, where $\{x,y,z\}=\{m,n,s\}$, then $E=x$ and the bounds are $0\leq\tilde{x} \leq x$, $D-x\leq \tilde{y} \leq D$, and $D-x\leq \tilde{z} \leq D$.
\item If $\max\{x,y\} \leq D \leq z$, with $\{x,y,z\}=\{m,n,s\}$, then $E=\frac{x+y-z+r}{2}$, and we have the bounds $D-y\leq\tilde{x} \leq x$, $D-x\leq\tilde{y} \leq y$, and $z-r\leq\tilde{z} \leq D$.
\item If $\max\{m,n,s\} \leq D$, then $E=r$ and the bounds become $m-r\leq\tilde{m} \leq m$, $n-r\leq\tilde{n} \leq n$, and $s-r\leq\tilde{s} \leq s$.
\end{enumerate}
In all these cases the sum of the upper bounds on $\tilde{m}$, $\tilde{n}$, and $\tilde{s}$ is $2D+E$, and the difference between each upper bound and the respective lower bound is $E$. \label{valofE}
\end{lem}
\begin{proof}
Note that $D=\frac{m+n+s-r}{2}$. Therefore, $m \lesseqqgtr D$ if and only if $m+r \lesseqqgtr n+s$, which is in turn equivalent to $\frac{m+n-s+r}{2} \lesseqqgtr n$, $\frac{m-n+s+r}{2} \lesseqqgtr s$, and $r\lesseqqgtr\frac{n-m+s+r}{2}$. Similar equivalences hold for $n \lesseqqgtr D$ and $s \lesseqqgtr D$. These show that the asserted value of $E$ in each case is bounded by, hence equals, the right hand side of the equation in Definition \ref{Edef}.

The bounds on $\tilde{m}$, $\tilde{n}$, and $\tilde{s}$ are clear in case $(i)$. In case $(ii)$, observe that since $\tilde{x}+\tilde{y}+\tilde{z}=2D$, the inequalities $\tilde{x} \leq x \leq D$, $\tilde{y} \leq D$, and $\tilde{z} \leq D$ imply that $\tilde{y}=2D-\tilde{x}-\tilde{z} \geq D-x$, and similarly $\tilde{z} \geq D-x$, completing the bounds in this case. For case $(iii)$ the inequalities $\tilde{x} \leq x \leq D$, $\tilde{y} \leq y \leq D$, and $\tilde{z} \leq D$ similarly yield $\tilde{y} \geq D-x$ and $\tilde{x} \geq D-y$, as well as $\tilde{z}=2D-\tilde{x}-\tilde{y} \geq 2D-x-y=z-r$ because $x+y+z=2D+r$, and the bounds follow. Finally, for case $(iv)$ the argument for $\tilde{z}$ in case $(iii)$ works for all three parameters, yielding the bounds.

When we sum the upper bounds in all these cases, we get $3D$, $2D+x$, $D+x+y=2D+\frac{x+y-z+r}{2}$, and $m+n+s=2D+r$ respectively, each of which equals $2D+E$. The last assertion follows as well once we note, in case $(iii)$, that the value of $E$ also equals $D-z+r=x+y-D$. This proves the lemma.
\end{proof}
We can now prove the desired result.
\begin{thm}
Let $m$, $n$, $s$, $r$, $D$, $E$ be as in Definition \ref{Edef}.
\begin{enumerate}[$(i)$]
\item The representation $V_{m} \otimes V_{n} \otimes V_{s}$ contains $\widetilde{E}+1$ independent copies of $V_{r}$.
\item The representation $V_{m} \otimes V_{n} \otimes V_{s} \otimes V_{r}$ contains $V_{0}$ with multiplicity $\widetilde{E}+1$.
\item There are $\binom{\widetilde{E}+2}{2}$-many non-zero operators $(f,g,h)\mapsto[f,g,h]_{\tilde{m},\tilde{n},\tilde{s}}$ with indices $0\leq\tilde{m} \leq m$, $0\leq\tilde{n} \leq n$, $0\leq\tilde{s} \leq s$, and $\tilde{m}+\tilde{n}+\tilde{s}=2D$, when the weights of $f$, $g$, and $h$ are not non-positive integers.
\item The space spanned by the operators from part $(iii)$ has dimension $\widetilde{E}+1$.
\end{enumerate} \label{numofops}
\end{thm}
The introduction of $\widetilde{E}$ in Definition \ref{Edef} is made for producing a single formula in each part of Theorem \ref{numofops}, as when $E<0$, these values equal 0. The assumption about the weights in parts $(iii)$ and $(iv)$ is required since otherwise some operators are expressible in terms of operators of lower degree, which may complicate the situation---see Remark \ref{tripBol} below.
\begin{proof}
First, Theorem \ref{tpdecom}, together with the associativity of tensor products over direct sums and Corollary \ref{V0intp}, gives that the multiplicities from parts $(i)$ and $(ii)$ must be the same. So, it suffices to prove part $(i)$.

For that, as we have $V_{m} \otimes V_{n}\cong\bigoplus_{i=0}^{\min\{m,n\}}V_{m+n-2i}$, we need to consider $\bigoplus_{i=0}^{\min\{m,n\}}(V_{m+n-2i}  \otimes V_{s})$, where each summand can contain $V_{r}$ at most once. The parity condition on $r$ is given by assumption, and then the $i$th summand contains $V_{r}$ if and only if the inequalities
\[\max\{s-m-n+2i,m+n-2i-s\}=|s-m-n+2i| \leq r \leq s+m+n-2i\] hold. Transforming them, and combining them with the restrictions on $i$ from Theorem \ref{tpdecom}, yields, using the value $D=\frac{m+n+s-r}{2}$, the equivalent form \[\max\{0,D-s\} \leq i\leq\min\big\{m,n,D,\tfrac{m+n-s+r}{2}\big\}.\]

If $D\leq s$, then the lower bound for $i$ is 0 and in each case of Lemma \ref{valofE}, the inequalities in its proof show that the upper bound equals $E$. Hence there are exactly $(\widetilde{E}+1)$-many possibilities for $i$.

If $D\geq s$, then the lower bound for $i$ is $D-s$. In case $(ii)$ of that lemma, the upper bound is $D$ and $E=s$. In case $(iii)$ with $D \geq n$ the upper bound is $n$ and $E=s+n-D=n-(D-s)$, while if $D \geq m$ in that case, then we get the upper bound $m$ and $E=s+m-D=m-(D-s)$. Finally, case $(iv)$ yields the upper bound $\frac{m+n-s+r}{2}$ with $E=r=\frac{m+n-s+r}{2}-(D-s)$. In total, in all these cases there are indeed $(\widetilde{E}+1)$-many possibilities for $i$. This establishes part $(i)$, and with it part $(ii)$.

Next, for part $(iii)$ we recall from Remark \ref{ineqs} that for $(\tilde{m},\tilde{n},\tilde{s})$ with even sum $2D$, representation-compatibility is equivalent to all three of the parameters being bounded by $D$. Combining this with the initial inequalities on $\tilde{m}$, $\tilde{n}$, and $\tilde{s}$, we denote $M:=\min\{m,D\}$, $N:=\min\{n,D\}$, and $S:=\min\{s,D\}$, and deduce that the number of representation-compatible triples with sum $2D$ equals the number of triples $(\tilde{m},\tilde{n},\tilde{s})$ with $0\leq\tilde{m} \leq M$, $0\leq\tilde{n} \leq N$, $0\leq\tilde{s} \leq S$, and $\tilde{m}+\tilde{n}+\tilde{s}=2D$. But then Lemma \ref{valofE} shows that in all cases this means $M-E\leq\tilde{m} \leq M$, $N-E\leq\tilde{n} \leq N$, $S-E\leq\tilde{s} \leq S$, $\tilde{m}+\tilde{n}+\tilde{s}=2D$, and $M+N+S=2D+E$, so in particular when $E<0$ there are no such triples, and part $(iii)$, and with it part $(iv)$, follow in this case.

Now, assume that $E\geq0$, so the set of such triples is in bijection with the set of complements $\hat{m}:=M-\tilde{m}$, $\hat{n}:=N-\tilde{n}$, and $\hat{s}:=S-\tilde{s}$, in a manner similar to Remark \ref{ineqs}. But the latter set is just the set of all triples of non-negative numbers that lie between 0 and $E$, and whose sum is $(2D+E)-2D=E$. In particular, the bounds are redundant, and we obtain the number of triples $(\hat{m},\hat{n},\hat{s})$ of non-negative integers with $\hat{m}+\hat{n}+\hat{s}=E$, which is $\binom{E+2}{2}$. As when the weights are not non-positive integers, each derivative $f^{(a)}$ with $0 \leq a\leq\tilde{m}$, any $g^{(b)}$ with $0 \leq b\leq\tilde{n}$, and every $h^{(c)}$ with $0 \leq c\leq\tilde{s}$ appear in the expression $[f,g,h]_{\tilde{m},\tilde{n},\tilde{s}}$, these operators are all distinct, which thus establishes part $(iii)$ in its entirety.

For part $(iv)$, recall that we saw in the proof of Lemma \ref{valofE} that if an operator with indices $0\leq\tilde{m} \leq M$, $0\leq\tilde{n} \leq N$, and $0\leq\tilde{s} \leq S$ is such that $\tilde{n}<N \leq D$, then $\tilde{m}$ and $\tilde{s}$ are strictly positive. Hence Proposition \ref{opdep} implies that the operator associated with the triple $(\tilde{m},\tilde{n},\tilde{s})$ is a linear combination of those arising from the triples $(\tilde{m}-1,\tilde{n}+1,\tilde{s})$ and $(\tilde{m},\tilde{n}+1,\tilde{s}-1)$. After iterating this process, we conclude that the space in question is spanned by the operators satisfying $\tilde{n}=N=\min\{n,D\}$, or equivalently that the complement $\hat{n}=N-\tilde{n}$ vanishes. As this means that the sum of the other complements equals $E$ (as seen in the previous paragraph), there are exactly $(E+1)$-many such operators.

It thus remains to show that the $E+1$ operators associated with the triples $(\tilde{m},N,\tilde{s})$, where $0\leq\tilde{m} \leq M$, $0\leq\tilde{s} \leq S$, and $\tilde{m}+\tilde{s}=2D-N$ are linearly independent. We thus take a non-trivial linear combination $\sum_{\tilde{m},\tilde{s}}c_{\tilde{m},\tilde{s}}[f,g,h]_{\tilde{m},N,\tilde{s}}$ of these operators, for generic modular forms $f$, $g$, and $h$, and prove that it does not vanish identically. By non-triviality, there exists a maximal $\tilde{m}_{*}$ such that $c_{\tilde{m}_{*},\tilde{s}_{*}}\neq0$, where $\tilde{s}_{*}:=2D-N-\tilde{m}_{*}$.

But we recall from Theorem \ref{tripop} that the terms $f^{(a)}g^{(b)}h^{(c)}$ that show up with non-zero coefficients in the formula for $[f,g,h]_{\tilde{m},\tilde{n},\tilde{s}}$ are precisely those with $0 \leq a\leq\tilde{m}$, $0 \leq b\leq\tilde{n}$, $0 \leq c\leq\tilde{s}$, and $a+b+c=D$ (under the assumption on the weights). In particular, we have the term $f^{(\tilde{m})}g^{(D-\tilde{m})}h$, whose coefficient $W_{\tilde{m},D-\tilde{m},0}$ from Corollary \ref{extvals} does not vanish when the weights are not non-positive integers. Thus the product $f^{(\tilde{m}_{*})}g^{(D-\tilde{m}_{*})}h$ appears in $c_{\tilde{m}_{*},\tilde{s}_{*}}[f,g,h]_{\tilde{m}_{*},N,\tilde{s}_{*}}$ with the coefficient $c_{\tilde{m}_{*},\tilde{s}_{*}}W_{\tilde{m}_{*},D-\tilde{m}_{*},0}\neq0$, but does not appear in any other operator $[f,g,h]_{\tilde{m},N,\tilde{s}}$ with $c_{\tilde{m},\tilde{s}}\neq0$ (by maximality).

In total, our linear combination contains the term $f^{(\tilde{m})}g^{(D-\tilde{m})}h$ with a non-zero coefficient, and thus it does not vanish identically. Therefore our $E+1$ operators are linearly independent, and part $(iv)$ is also established in full. This completes the proof of the theorem.
\end{proof}
The assumption on the weights in Theorem \ref{numofops} can be relaxed to exclude only the integers between 0 and $1-m$ for $k$, those lying between 0 and $1-n$ for $\ell$, and those in the interval $[1-s,0]$ for $p$, as in Remark \ref{notunique} below.

The case $r=0$ in Theorem \ref{numofops} is equivalent, via Remark \ref{ineqs}, to the fact that $E$ from Definition \ref{Edef} equals 0 if $(m,n,s)$ is representation-compatible and is negative otherwise. In other words, the copy of $V_{0}$ and of the operator associated with $(m,n,s)$ is unique in the former case. The case $r=1$ of that theorem, in which the value of $E$ from that definition is either 1, 0, or negative, corresponds to Propositions \ref{opdep} and \ref{redtrip}, Remark \ref{notallrc}, and the first part of Remark \ref{V1V2mult}. Proposition \ref{sum2D+2}, Remark \ref{2D+2low}, and the second part of Remark \ref{V1V2mult} correspond to the case $r=2$ of Theorem \ref{numofops}, where $E$ can be 2, 1, 0, or negative.

\begin{rmk}
Lemma \ref{iBol} (or the expression from Theorem \ref{tripop} directly) implies that when $m\geq1$ and $k$ is a non-positive integer between $1-m$ and 0, the expression for $[f,g,h]_{m,n,s}$ reduces to a formula involving $f^{(1-k)}$ (of weight $2-k$) and its derivatives up to order $m+k-1$. Then replacing $m$ by $m+k-1$ and $D$ by $D+k-1$ yields $r=1-k$, and therefore a value of $E$ that in general can be larger than 0. Hence in general $[f,g,h]_{m,n,s}$ does not reduce to a single operator of the type $[f^{(1-k)},g,h]_{\tilde{m},\tilde{n},\tilde{s}}$, but rather to a linear combination of such operators (the case $k=0$ corresponds precisely to Proposition \ref{redtrip}, for example). Making similar assumptions on the weights $\ell$ or $p$ (or on several simultaneously), and applying Remark \ref{ionGH}, produces similar results, analogously to Remark \ref{BolG}, with the operator vanishing when applied in certain combinations (see Remark \ref{notunique} for a possible connection with this phenomenon). \label{tripBol}
\end{rmk}

\smallskip

We conclude the section by comparing our trilinear operators with constructions from the literature. First, given some integer $D>0$ and a collection of real numbers $\{\sigma_{i}\}_{i=1}^{t}$, consider the map
\begin{equation}
\{f_{i}\}_{i=1}^{t}\mapsto\sum_{\sum_{i=1}^{t}a_{i}=D}\prod_{i=1}^{t}\frac{\sigma_{i}^{a_{i}}}{a_{i}!}\prod_{i=1}^{t}\frac{f_{i}^{(a_{i})}}{k_{i}+a_{i}-1}, \label{Lee}
\end{equation}
where the $a_{i}$'s in each summand are non-negative integers, as a differential operator on modular forms of respective weights $k_{i}$. Then Theorem 3.1 of \cite{[L]} states that this expression produces a modular form of weight $\sum_{i=1}^{t}k_{i}+2D$ if and only if $\sum_{i=1}^{t}\sigma_{i}=0$. We restrict to $D>0$ since $D=0$ gives the product of the $f_{i}$'s for any specific choice of $\sigma_{i}$.

We will consider only $t\leq3$ in Equation \eqref{Lee}, in which we take $f_{1}=f$, $k_{1}=k$, $f_{2}=g$, $k_{2}=\ell$, and if $t=3$ then also $f_{3}=h$ and $k_{3}=p$. For the real parameters we shall write $\sigma_{1}=\sigma$, $\sigma_{2}=\rho$, and also $\sigma_{3}=\omega$ in case $t=3$. This equation is nontrivial only for $t\geq2$, since when $t=1$ the zero sum property implies that $\sigma=0$ and hence the operator vanishes.

Now, if $t=2$ and $D=m$, so that $\rho=-\sigma$, the expression from \cite{[L]} is easily seen to be just $\frac{\sigma^{m}}{m!(k+m-1)!(\ell+m-1)!}[f,g]_{m}$, thus reproducing the known Rankin--Cohen bracket (up to a scalar multiple), as expected.

For $t=3$, the linear dependence from Proposition \ref{opdep} implies that when expressing a trilinear operator as a linear combination of our operators, we must choose a subset of such operators that serve as a basis. Since our only parameter is the degree $D$, Remark \ref{ineqs} implies that we can take $m=n=s=r=D$ (so that indeed $m+n+s=2D+r$). Then the parameter $E$ from Definition \ref{Edef} equals $D$ as well (apply any case of Lemma \ref{valofE}), and the basis that we take, as in the end of the proof of Theorem \ref{numofops}, consists of $\{[\cdot,\cdot,\cdot]_{D-q,D,q}\}_{q=0}^{D}$. Using this basis, we express the operator from Equation \eqref{Lee} as follows.
\begin{prop}
For $t=3$ and real numbers $\sigma$, $\omega$, and $\rho=-\sigma-\omega$, the operator from Equation \eqref{Lee} takes $f$, $g$, and $h$ to the combination \[\sum_{q=0}^{D}\frac{\sigma^{D-q}(-\omega)^{q}}{q!(D-q)!}\cdot\frac{[f,g,h]_{D-q,D,q}}{(k+q-1)!(\ell+D-1)!(p+D-q-1)!}.\] \label{forLee}
\end{prop}

\begin{proof}
Applying part $(i)$ of Proposition \ref{singelt} with $m=D-q$ ,$n=D$, and $s=q$ shows that the coefficient of $f^{(a)}g^{(b)}h^{(c)}$ in $[f,g,h]_{D-q,D,q}$ is
\begin{equation}
\textstyle{(-1)^{q+b}\binom{D-q}{a}\binom{q}{c}\frac{(k+q-1)!}{(k+a-1)!}\frac{(\ell+D-1)!}{(\ell+b-1)!}\frac{(p+D-q-1)!}{(p+c-1)!}}. \label{nDabc}
\end{equation}
Dividing by the asserted denominator yields the second product term in Equation \eqref{Lee}, and after multiplying by the remaining asserted coefficient and summing over $q$, we get a coefficient of $(-1)^{b}\sum_{q=c}^{D-a}\frac{\sigma^{D-q}\omega^{q}}{a!(D-q-a)!c!(q-c)!}$ (where the restrictions on $q$ arise from the vanishing of either $\binom{D-q}{a}$ or $\binom{q}{c}$).

We write $q=c+t$ for $0 \leq t \leq D-a-c=b$, so that $\frac{\sigma^{D-q}}{a!}=\frac{\sigma^{a}}{a!}\sigma^{b-t}$ and $\frac{\omega^{q}}{c!}=\frac{\omega^{c}}{c!}\omega^{t}$. The Binomial Theorem and the value of $\rho$ express the coefficient as \[\textstyle{(-1)^{b}\frac{\sigma^{a}}{a!}\frac{\omega^{c}}{c!}\sum_{t=0}^{b}\frac{\sigma^{b-t}\omega^{t}}{t!(b-t)!}=(-1)^{b}\frac{\sigma^{a}}{a!}\frac{\omega^{c}}{c!}\frac{(\sigma+\omega)^{b}}{b!}=\frac{\sigma^{a}}{a!}\frac{\omega^{c}}{c!}\frac{\rho^{b}}{b!}},\]
which is the coefficient in Equation \eqref{Lee}. This proves the proposition.
\end{proof}
Since Theorem 3.1 of \cite{[L]} shows that the operators from Equation \eqref{Lee} span all the multilinear operators with a fixed number of modular forms and a fixed value of $D$, Proposition \ref{forLee} has the following immediate consequence.
\begin{cor}
The trilinear operators $[\cdot,\cdot,\cdot]_{m,n,s}$, for $(m,n,s)$ running over the representation-compatible triples of sum $2D$, span all the (formal) trilinear operators $\mathcal{M}_{k}\times\mathcal{M}_{\ell}\times\mathcal{M}_{p}\to\mathcal{M}_{k+\ell+p+2D}$. The subset $\{[\cdot,\cdot,\cdot]_{D-q,D,q}\}_{q=0}^{D}$ forms a basis for this space of operators. \label{span}
\end{cor}

\smallskip

We now use this property to obtain an expression for the trilinear construction obtained from applying the Rankin--Cohen construction twice.
\begin{prop}
Let $f$, $g$, $h$, $k$, $\ell$, and $p$ be as above, and take two non-negative integers $t$ and $q$. Then we have the equality \[[[f,g]_{t},h]_{q}=\sum_{s=0}^{q}\textstyle{\Big[\binom{q}{s}\frac{(k+\ell+2t+q-1)!}{(k+\ell+2t+q-s-1)!}\frac{(p+q-1)!}{(p+s-1)!}\Big/ \frac{(\ell+t+q-1)!}{(\ell+t-1)!}\Big]}[f,g,h]_{t+q-s,t+q,s}.\] \label{twiceRC}
\end{prop}

\begin{proof}
Since the weight of $[[f,g]_{t},h]_{q}$ is $(k+\ell+2t)+p+2q$, the degree of the generating operator is $D=t+q$. Moreover, the derivatives of $h$ in $[[f,g]_{t},h]_{q}$ only go up to order $q$. Thus in Definition \ref{Edef} we have $m=n=t+q$ and $s=q$, hence $r=q$ as well (since $D=t+q$), and any of the latter two cases of Lemma \ref{valofE} yields $E=q$ as well. The proof of Theorem \ref{numofops} implies that the operators $\{[\cdot,\cdot,\cdot]_{t+q-s,t+q,s}\}_{s=0}^{q}$ are thus a basis for the corresponding space. Moreover, we recall from Corollary \ref{span} that $\{[\cdot,\cdot,\cdot]_{t+q-s,t+q,s}\}_{s=0}^{t+q}$ form a basis for the space of trilinear operators yielding the desired weight.

We now recall from the proof of Proposition \ref{forLee} that the coefficient of $f^{(a)}g^{(b)}h^{(c)}$ in $[f,g,h]_{D-s,D,s}$ is given by substituting $q=s$ in Equation \eqref{nDabc}. The binomial coefficients imply that it vanishes unless $c \leq s$ and $a \leq D-s$. Hence if $b=0$, then $a=D-c$, so this coefficient reduces to $(-1)^{s}(\ell+D-1)!/(\ell-1)!$ when $c=s$, and vanishes otherwise. Thus, the coefficient of $f^{(D-c)}g^{(D)}h^{(c)}$ in a combination $\sum_{s=0}^{D}\alpha_{s}[f,g,h]_{D-s,D,s}$ equals $(-1)^{c}\alpha_{c}(\ell+D-1)!/(\ell-1)!$, which is non-zero if and only if $\alpha_{c}$ is. In particular, if such a differential operator does not involve terms $f^{(a)}g^{(b)}h^{(c)}$ with $c>q$, then it is indeed spanned by $\{[\cdot,\cdot,\cdot]_{t+q-s,t+q,s}\}_{s=0}^{q}$ as a basis.

It thus follows that we may indeed write $[[f,g]_{t},h]_{q}$ as a linear combination $\sum_{s=0}^{q}\alpha_{s}[f,g,h]_{t+q-s,t+q,s}$ (where $\{\alpha_{s}\}_{s=0}^{q}$ do not depend on $f$, $g$, and $h$). Moreover, the previous paragraph shows that the coefficient of $f^{(t+q-s)}gh^{(s)}$ in the linear combination is precisely $(-1)^{s}\alpha_{s}(\ell+t+q-1)!/(\ell-1)!$.

To compute $\alpha_{s}$, we thus have to evaluate the coefficient in question in $[[f,g]_{t},h]_{q}$, and multiply it by $(-1)^{s}(\ell-1)!/(\ell+t+q-1)!$. By definition, $[[f,g]_{t},h]_{q}$ is a linear combination of $[f,g]_{t}^{(r)}h^{(q-r)}$ over $0 \leq r \leq q$, so we only need to consider the contributions from the summand with $r=q-s$. We thus wish to compute the coefficient of $f^{(t+q-s)}gh^{(s)}$ in \[\textstyle{(-1)^{s}\binom{q}{s}\frac{(k+\ell+2t+q-1)!}{(k+\ell+2t+q-s-1)!}\frac{(p+q-1)!}{(p+s-1)!}[f,g]_{t}^{(q-s)}h^{(s)}},\] which means that $\alpha_{s}$ equals the coefficient of $f^{(t+q-s)}g$ in \[\textstyle{\binom{q}{s}\frac{(k+\ell+2t+q-1)!}{(k+\ell+2t+q-s-1)!}\frac{(p+q-1)!}{(p+s-1)!}\frac{(\ell-1)!}{(\ell+t+q-1)!}[f,g]_{t}^{(q-s)}}.\] Now, $[f,g]_{t}$ is a linear combination of terms $f^{(r)}g^{(t-r)}$ for $0\leq r\leq t$. Hence $[f,g]_{t}^{(q-s)}$ is the corresponding linear combination of $(f^{(r)}g^{(t-r)})^{(q-s)}$. But for $r<t$, each resulting term in the expansion via the product rule contains a non-trivial derivative of $g$, hence cannot contribute to the coefficient of $f^{(t+q-s)}g$. In other words, the coefficient of $f^{(t+q-s)}g$ in $[f,g]_{t}$ equals its coefficient in $\frac{(\ell+t-1)!}{(\ell-1)!}(f^{(t)}g)^{(q-s)}$. But by the general Leibniz rule, this coefficient simply equals $\frac{(\ell+t-1)!}{(\ell-1)!}$. By plugging this into our expression, we obtain our desired result. This completes the proof of the proposition.
\end{proof}
One can prove Proposition \ref{twiceRC} directly as well, by comparing the coefficients of $f^{(a)}g^{(b)}h^{(c)}$ on both sides. However, this requires numerous combinatorial manipulations of binomial coefficients, so we content ourselves with this proof.

\section{Alternative Constructions \label{AltConst}}

This section presents alternative constructions for the operators from Theorem \ref{tripop}. These calculations will be used to prove our uniqueness result, as well as for introducing, in the subsequent paper \cite{[MZ]}, the natural quadrilinear operators, as well as some results for operators involving even more modular forms.

\smallskip

Given a representation-compatible triple $(m,n,s)$ as in Definition \ref{msnrc}, the appearance of $V_{s}$ inside $V_{m} \otimes V_{n}$ (via Lemma \ref{repcomp}) implied the construction, from Proposition \ref{embmns}, of an equivariant embedding $\iota_{m,n}^{s}:V_{s} \to V_{m} \otimes V_{n}$. In the opposite direction, there must be an equivariant projection from $V_{m} \otimes V_{n}$ onto $V_{s}$, which is unique up to scalar multiplication. Recalling the pairings $\langle\cdot,\cdot\rangle_{s}$ on $V_{s}$ and $\langle\cdot,\cdot\rangle_{m,n}$ on $V_{m} \otimes V_{n}$, which are both non-degenerate (the former via Proposition \ref{pairVm}, and then the latter as the tensor product of $\langle\cdot,\cdot\rangle_{m}$ and $\langle\cdot,\cdot\rangle_{n}$), we would like to define the projection to be dual to $\iota_{m,n}^{s}$. In order to do so, we begin with the following evaluation.
\begin{lem}
The images $\iota_{m,n}^{s}(V_{s})$ with different values of $s$ such that $(m,n,s)$ is representation-compatible are mutually orthogonal. Composing the pairing $\langle\cdot,\cdot\rangle_{m,n}$ with $\iota_{m,n}^{s}$, where $2D=m+n+s$, multiplies the original pairing $\langle\cdot,\cdot\rangle_{s}$ by the factor $\frac{(D-m)!(D-n)!(D-s)!(D+1)!}{m!n!(s+1)!}$. \label{orthemb}
\end{lem}

\begin{proof}
The first assertion follows immediately from the fact that non-isomorphic irreducible sub-representations must be orthogonal in any equivariant pairing. Moreover, for one $s$ with $(m,n,s)$ representation compatible (and summing to $2D$), the composition $\langle\iota_{m,n}^{s}(\cdot),\iota_{m,n}^{s}(\cdot)\rangle_{m,n}:V_{s}\times V_{s}\to V_{0}$ is an equivariant map. As $V_{s} \otimes V_{s}$ contains a single copy of $V_{0}$, every such map must be a constant multiple of the previously-constructed pairing $\langle\cdot,\cdot\rangle_{s}$, so we only need to determine the constant.

For this it suffices to take two elements which pair non-trivially under $\langle\cdot,\cdot\rangle_{s}$, and evaluate their pairing under $\langle\iota_{m,n}^{s}(\cdot),\iota_{m,n}^{s}(\cdot)\rangle_{m,n}$. We take $v_{\tau}^{s}$ and $u^{s}$, where Proposition \ref{pairVm} yields $\langle v_{\tau}^{s},u^{s} \rangle_{s}=1$, so that the constant in question is just $\langle\iota_{m,n}^{s}(v_{\tau}^{s}),\iota_{m,n}^{s}(u^{s})\rangle_{m,n}$, which we now evaluate.

Now, we have the equalities $\iota_{m,n}^{s}(u^{s})=(u^{D-n} \otimes u^{D-m})(v_{\tau} \otimes u-u \otimes v_{\tau})^{D-s}$ and $\iota_{m,n}^{s}(v_{\tau}^{s})=Y_{\tau}^{s}(u^{D-n} \otimes u^{D-m})(v_{\tau} \otimes u-u \otimes v_{\tau})^{D-s}/s!$ via Proposition \ref{embmns} and its proof, and the latter was seen to be $(v_{\tau}^{D-n} \otimes v_{\tau}^{D-m})(v_{\tau} \otimes u-u \otimes v_{\tau})^{D-s}$. Using Proposition \ref{pairVm} and the equality $m+n+s=2D$ we consequently obtain
\begin{align*}
\langle\iota_{m,n}^{s}(v_{\tau}^{s}),\iota_{m,n}^{s}(u^{s})\rangle_{m,n}=\langle & (v_{\tau}^{D-n} \otimes v_{\tau}^{D-m})(v_{\tau} \otimes u-u \otimes v_{\tau})^{D-s}, \\ & (u^{D-n} \otimes u^{D-m})(v_{\tau} \otimes u-u \otimes v_{\tau})^{D-s}\rangle_{m,n}= \\
=\sum_{i=0}^{D-s}\sum_{j=0}^{D-s}\textstyle{(-1)^{i+j}\binom{D-s}{i}\binom{D-s}{j}}\langle & v_{\tau}^{m-i}u^{i} \otimes v_{\tau}^{D-m+i}u^{D-s-i}, \\ & v_{\tau}^{D-s-j}u^{D-m+j} \otimes v_{\tau}^{j}u^{n-j}\rangle_{m,n}= \\
=\sum_{i=0}^{D-s}\sum_{j=0}^{D-s}\textstyle{(-1)^{i+j}\binom{D-s}{i}\binom{D-s}{j}} & \frac{(-1)^{D-s-j}\delta_{m-i+D-s-j,m}(-1)^{j}\delta_{D-m+i+j,n}}{\binom{m}{j}\binom{n}{i}}.
\end{align*}
The two delta symbols equal just $\delta_{i+j,D-s}$, so we can substitute $j=D-s-i$ and turn the expression into $\sum_{i=0}^{D-s}\binom{D-s}{i}^{2}\big/\binom{m}{D-s-i}\binom{n}{i}$. Using the value of $D$ we get $\binom{D-s}{i}\big/\binom{m}{D-s-i}=\binom{D-n+i}{i}\big/\binom{m}{D-s-i}$ and $\binom{D-s}{i}\big/\binom{n}{i}=\binom{n-i}{D-s-i}\big/\binom{m}{D-s-i}$, so that our constant is given by \[\langle\iota_{m,n}^{s}(v_{\tau}^{s}),\iota_{m,n}^{s}(u^{s})\rangle_{m,n}=\textstyle{\big[\sum_{i=0}^{D-s}\binom{D-n+i}{i}\binom{n-i}{D-s-i}\big]/\binom{m}{D-s}\binom{n}{D-s}}.\]

For evaluating the latter sum, we write $\binom{D-n+i}{i}=(-1)^{i}\binom{n-D-1}{i}$ as well as $\binom{n-i}{D-s-i}=(-1)^{D-s-i}\binom{D-n-s-1}{D-s-i}=(-1)^{D-s-i}\binom{m-D-1}{D-s-i}$, so using Vandermonde's identity our numerator becomes \[(-1)^{D-s}\!\sum_{i=0}^{D-s}\!\!\textstyle{\binom{n-D-1}{i}\!\binom{m-D-1}{D-s-i}\!=\!(-1)^{D-s}\binom{n+m-2D-2}{D-s}\!=\!(-1)^{D-s}\binom{-2-s}{D-s}}\!=\!\binom{D+1}{D-s}\!.\] Expanding all the binomial coefficients in the quotient $\binom{D+1}{D-s}\big/\binom{m}{D-s}\binom{n}{D-s}$ yields the desired result. This proves the lemma.
\end{proof}
When $s=m+n=D$ the coefficient from Lemma \ref{orthemb} reduces to 1, and if $s=m+n-2$ and $D=m+n-1=s+1$ then it equals $\frac{m+n}{mn}$. Near the other extremal case, assume that $m \geq n$, and then for $s=m-n$ and $D=m$ the coefficient equals $\frac{m+1}{m-n+1}$, while for $s=m-n+2$ and $D=m+1$ it becomes $\frac{(m+1)(m+2)}{n(m-n+2)(m-n+3)}$. We also remark that the collection of embeddings $\iota_{m,n}^{s}$ from Proposition \ref{embmns}, together with the orthogonality from Lemma \ref{orthemb} and a comparison of dimensions, produces a direct proof of Theorem \ref{tpdecom}.

\begin{cor}
For every $0 \leq a \leq m$ and $0 \leq b \leq n$, the simple tensor $v_{\tau}^{a}u^{m-a} \otimes v_{\tau}^{b}u^{n-b}$ decomposes as \[\sum_{s}C_{s}\sum_{r}\textstyle{(-1)^{r}\binom{D-s}{r}\binom{D-n}{m-a-r}\binom{D-m}{b-r}\iota_{m,n}^{s}(v_{\tau}^{s-D+a+b}u^{D-a-b})\big/\binom{m}{a}\binom{n}{b}}\!,\] where $s$ runs over the set of integers satisfying $s\geq|m+n-2a-2b|$ and such that $(m,n,s)$ is representation compatible, and given such a value of $s$ we have $2D=m+n+s$ and $C_{s}:=\frac{m!n!(s+1)!}{(D-m)!(D-n)!(D-s)!(D+1)!}$. \label{decomemb}
\end{cor}
The condition $s\geq|m+n-2a-2b|$ is in fact implied by the condition that the binomial coefficients are non-zero.

\begin{proof}
By Lemma \ref{orthemb}, the images of the embeddings from Proposition \ref{embmns} are orthogonal and generate $V_{m} \otimes V_{n}$. Hence every $\lambda$ in that representation can be written uniquely as $\sum_{t}\sum_{d=0}^{t}\alpha_{t,d}\iota_{m,n}^{t}(v_{\tau}^{d}u^{t-d})$, where $t$ runs over all the numbers between $|m-n|$ and $m+n$ which have the same parity as the limits (see Lemma \ref{repcomp}). The non-degeneracy of the pairing allows us to determine $\lambda$ by evaluating the pairing $\langle\lambda,\iota_{m,n}^{s}(v_{\tau}^{c}u^{s-c})\rangle_{m,n}$ for every $s$ with $(m,n,s)$ representation compatible and every $0 \leq c \leq s$. But the orthogonality from Lemma \ref{orthemb} implies that the pairing $\langle\lambda,\iota_{m,n}^{s}(v_{\tau}^{c}u^{s-c})\rangle_{m,n}$ depends only on the coefficient $\alpha_{t,d}$ with $t=s$ and $d=s-c$. Correspondingly, the value of the pairing is $(-1)^{c}\alpha_{s,s-c}\big/C_{s}\binom{s}{c}$, where $C_{s}$ was defined in the statement of the lemma.

We apply this to $\lambda=v_{\tau}^{a}u^{m-a} \otimes v_{\tau}^{b}u^{n-b}$, so we must compute its pairing with $\iota_{m,n}^{s}(v_{\tau}^{c}u^{s-c})$. Expanding via Proposition \ref{embmns} and applying Proposition \ref{pairVm}, only the summands in which $j+r=m-a$ and $n-b=D-s+c-j-r$ show up. Using the equality $2D=m+n+s$, this means that given $s$, the pairing vanishes unless $c=D-a-b$, and this value $\frac{m+n+s}{2}-a-b$ lies between 0 and $s$ if and only if $s\geq|m+n-2a-2b|$. Hence in the expansion of $v_{\tau}^{a}u^{m-a} \otimes v_{\tau}^{b}u^{n-b}$ only the terms $\iota_{m,n}^{s}(v_{\tau}^{s-c}u^{c})$ for such $s$ and with $c=D-a-b$ appear as desired, and we need to determine the coefficient $\alpha_{s,s-c}$ for such $s$ and $c$.

But noting that $c-j=n-D+s-b+r$ equals $(D-m)-(b-r)$, and that the signs $(-1)^{m-a}$ and $(-1)^{n-b}$ from the pairing combine with $(-1)^{D-s-r}$ to $(-1)^{r+c}$, we deduce that \[\langle\lambda,\iota_{m,n}^{s}(v_{\tau}^{c}u^{s-c})\rangle_{m,n}=\textstyle{\sum_{r}(-1)^{r+c}\binom{D-s}{r}\binom{D-n}{m-a-r}\binom{D-m}{b-r}\big/\binom{m}{a}\binom{n}{b}\binom{s}{c}}.\] Comparing this with $(-1)^{c}\alpha_{s,s-c}\big/C_{s}\binom{s}{c}$ yields the desired expression for $\alpha_{s,s-c}$, and with it the desired decomposition. This proves the corollary.
\end{proof}

\smallskip

We can now define the normalized projection from $V_{m} \otimes V_{n}$ onto $V_{s}$.
\begin{prop}
Let a representation-compatible triple $(m,n,s)$ be given, with $m+n+s=2D$, and we set $\pi_{m,n}^{s}:V_{m} \otimes V_{n} \to V_{s}$ to be the linear map sending the basic tensor $v_{\tau}^{a}u^{m-a} \otimes v_{\tau}^{b}u^{n-b}$ to \[\textstyle{\Big[\sum_{r}(-1)^{r}\binom{D-s}{r}\binom{D-n}{m-a-r}\binom{D-m}{b-r}\big/\binom{m}{a}\binom{n}{b}\Big]v_{\tau}^{s-D+a+b}u^{D-a-b}}\] if $s\geq|m+n-2a-2b|$, and to 0 otherwise. Then $\pi_{m,n}^{s}$ is $\operatorname{SL}_{2}(\mathbb{C})$-equivariant, and it is dual to $\iota_{m,n}^{s}$ in the sense that the equality \[\langle\lambda,\iota_{m,n}^{s}(\nu)\rangle_{m,n}=\langle\pi_{m,n}^{s}(\lambda),\nu\rangle_{s}\] holds for every $\lambda \in V_{m} \otimes V_{n}$ and $\nu \in V_{s}$. \label{projform}
\end{prop}

\begin{proof}
We have to show that for every $\lambda \in V_{m} \otimes V_{n}$ and every $\gamma\in\operatorname{SL}_{2}(\mathbb{C})$, we have $\gamma\pi_{m,n}^{s}(\lambda)=\pi_{m,n}^{s}(\gamma\lambda)$. Theorem \ref{tpdecom} and Proposition \ref{embmns} allow us to write $\lambda$ as $\sum_{t}\iota_{m,n}^{t}(\mu_{t})$, where $\mu_{t}$ is a (uniquely defined) element of $V_{t}$ for every $t$ such that $(m,n,t)$ is representation-compatible. But Corollary \ref{decomemb} implies that when $\lambda=v_{\tau}^{a}u^{m-a} \otimes v_{\tau}^{b}u^{n-b}$ then the corresponding value of each $\mu_{s}$ is $C_{s}\pi_{m,n}^{s}(v_{\tau}^{a}u^{m-a} \otimes v_{\tau}^{b}u^{n-b})$. It follows, by linearity, that for every $\lambda$ and $s$ we have the equality $\pi_{m,n}^{s}(\lambda)=\mu_{s}/C_{s}$.

We apply this to $\lambda$ and to $\gamma\lambda$, use the $\operatorname{SL}_{2}(\mathbb{C})$-equivariance of $\iota_{m,n}^{t}$ from Proposition \ref{embmns}, and obtain the equality  \[\textstyle{\pi_{m,n}^{s}(\gamma\lambda)=\pi_{m,n}^{s}\big(\gamma\sum_{t}\iota_{m,n}^{t}(\mu_{t})\big)\!=\pi_{m,n}^{s}\big(\sum_{t}\iota_{m,n}^{t} (\gamma\mu_{t})\big)=\gamma\mu_{s}/C_{s}=\gamma\pi_{m,n}^{s}(\lambda)},\] establishing the first assertion. Moreover, Lemma \ref{orthemb} implies that \[\langle\lambda,\iota_{m,n}^{s}(\nu)\rangle_{m,n}=\langle\iota_{m,n}^{s}(\mu_{s}),\iota_{m,n}^{s}(\nu)\rangle_{m,n}=\langle\mu_{s},\nu\rangle_{s}/C_{s}=\langle\pi_{m,n}^{s}(\lambda),\nu\rangle_{s},\] yielding the second assertion as well. This proves the proposition.
\end{proof}
The $\operatorname{SL}_{2}(\mathbb{C})$-equivariance of $\pi_{m,n}^{s}$ from Proposition \ref{projform} can also of course be established directly, without using that of the $\iota_{m,n}^{t}$'s, but this calculation is significantly longer. The duality also holds with the variables lying on reversed sides of the pairing, either by using the same argument or by noticing that both pairings have the same symmetry $(-1)^{s}=(-1)^{m+n}$---see Remark \ref{parity}.

\begin{rmk}
It follows, either from the definition of the projection in Proposition \ref{projform} or from combining its result with Remark \ref{symiota}, that applying the natural isomorphism from $V_{m} \otimes V_{n}$ onto $V_{n} \otimes V_{m}$ and then applying $\pi_{n,m}^{s}$ yields $(-1)^{D-s}$ times the original projection $\pi_{m,n}^{s}$. We also observe that in the case $s=m+n=D$ in Proposition \ref{projform}, we have $D-s=0$ hence the only contributing summand arises from $r=0$, and thus $\binom{D-n}{m-a-r}=\binom{m}{a}$ as well as $\binom{D-m}{b-r}=\binom{n}{b}$. As $C_{m+n}=1$, this is thus the usual projection from $V_{m} \otimes V_{n}$ onto $V_{m+n}$ taking $v_{\tau}^{a}u^{m-a} \otimes v_{\tau}^{b}u^{n-b}$ to $v_{\tau}^{a+b}u^{m+n-a-b}$. The sign $(-1)^{D-s}=+1$ shows moreover that it coincides with the projection from $V_{n} \otimes V_{m}$. \label{projmax}
\end{rmk}

We draw an immediate consequence from Proposition \ref{projform}.
\begin{cor}
If $F$, $G$, and $H$ are the vector-valued modular forms with respective representations $V_{m}$, $V_{n}$, and $V_{s}$ that are associated with the scalar-valued modular forms $f$, $g$, and $h$ respectively via Theorem \ref{constVVMF}, then we have \[\langle\pi_{m,n}^{s}(F \otimes G),H\rangle_{s}=[f,g,h]_{m,n,s}.\] \label{altmns}
\end{cor}

\begin{proof}
The proof of Theorem \ref{tripop} determines the value of $[f,g,h]_{m,n,s}$ at some $\tau\in\mathcal{H}$ as the pairing $\big\langle F(\tau) \otimes G(\tau),\iota_{m,n}^{s}\big(H(\tau)\big) \big\rangle_{m,n}$. By Proposition \ref{projform}, this coincides with $\big\langle\pi_{m,n}^{s}\big(F(\tau) \otimes G(\tau)\big),H(\tau)\big\rangle_{s}$. This proves the corollary.
\end{proof}
Corollary \ref{altmns} can be obtained directly by explicitly expanding both sides, which would give, via Lemma \ref{homrep} and the equivariance from Proposition \ref{projform} and that of the pairing $\langle\cdot,\cdot\rangle_{s}$, an alternative proof of Theorem \ref{tripop}. Using Remark \ref{projmax}, it also produces another proof of Corollary \ref{exttrip}.

\begin{rmk}
As mentioned above, the duality from Proposition \ref{projform} also holds when we interchange the order in both pairings. Therefore, analogously to Corollary \ref{altmns}, we have $[f,g,h]_{m,n,s}=\big\langle F,\pi_{n,s}^{m}\big(G\otimes H\big)\big\rangle_{m}$ by  Corollary \ref{altconst}.\label{formwithpi}
\end{rmk}

We briefly discuss the other extreme case for the value of $s$.
\begin{rmk}
If $s=0$, so that $V_{0}=\mathbb{C}$ is spanned by 1, and $m=n=D$, then the sum over $r$ in Proposition \ref{projform} is restricted to $r=b=m-a$, meaning that $v_{\tau}^{a}u^{m-a} \otimes v_{\tau}^{b}u^{n-b}$ is taken to $(-1)^{b}\big/\binom{m}{b}$ if $b=m-a$ (one instance of $\binom{m}{a}$ cancels out) and to 0 otherwise. Hence in this case Corollary \ref{altmns} produces the equality $\pi_{m,m}^{0}(F \otimes G)=[f,g]_{m}$, and we get yet another proof of Theorem \ref{RCreps}. The duality in Proposition \ref{projform} can be used to express $[f,g]_{m}$ as the pairing of $F \otimes G$ with the $\iota_{m,m}^{0}$-image of $1 \in V_{0}$, which is equal, by the proof of Proposition \ref{embmns}, to $\sum_{r=0}^{m}(-1)^{m-r}\binom{m}{r}v_{\tau}^{r}u^{m-r} \otimes v_{\tau}^{m-r}u^{r}=(v_{\tau} \otimes u-u \otimes v_{\tau})^{m} \in V_{m} \otimes V_{m}$ (and indeed, a direct evaluation of the $\langle\cdot,\cdot\rangle_{m,m}$-pairing of $F(\tau) \otimes G(\tau)$ with this element gives the value of $[f,g]_{m}$ at $\tau$). \label{pimm0}
\end{rmk}

\smallskip

We give, for completeness, the explicit formula for the $\operatorname{SL}_{2}(\mathbb{C})$-equivariant projection from $V_{m} \otimes V_{n} \otimes V_{s}$ onto $V_{0}$ for any representation-compatible triple $(m,n,s)$, with the usual degree $D$, as follows.
\begin{cor}
The map $\pi_{m,n,s}^{0}:=\pi_{s,s}^{0}\circ(\pi_{m,n}^{s}\otimes\operatorname{Id}_{V_{s}})$, which is defined, for a representation-compatible triple $(m,n,s)$ with $m+n+s=2D$, as a composite map $V_{m} \otimes V_{n} \otimes V_{s} \to V_{s} \otimes V_{s} \to V_{0}$, is $\operatorname{SL}_{2}(\mathbb{C})$-equivariant, and takes the simple tensor $v_{\tau}^{a}u^{m-a} \otimes v_{\tau}^{b}u^{n-b} \otimes v_{\tau}^{c}u^{s-c}$ to \[\textstyle{\sum_{r}(-1)^{r+c}\binom{D-s}{r}\binom{D-n}{m-a-r}\binom{D-m}{b-r}\big/\binom{m}{a}\binom{n}{b}\binom{s}{c}}\] when $a+b+c=D$, and to 0 otherwise. \label{projV0}
\end{cor}

\begin{proof}
The $\operatorname{SL}_{2}(\mathbb{C})$-equivariance follows from that of $\pi_{m,n}^{s}$ and of $\pi_{s,s}^{0}$, via Proposition \ref{projform}. We can then apply the formula for $\pi_{m,n}^{s}$ given in that proposition, evaluate the $\pi_{s,s}^{0}$-image of the resulting expression using Remark \ref{pimm0}, and get the asserted formula. This proves the corollary.
\end{proof}
Given modular forms $f$, $g$, and $h$, with the corresponding vector-valued analogues $F$, $G$, and $H$ from Theorem \ref{constVVMF} (having the usual parameters), applying $\pi_{m,n,s}^{0}$ from Corollary \ref{projV0} to $F(\tau) \otimes G(\tau) \otimes H(\tau)$ yields the value of $[f,g,h]_{m,n,s}$ at $\tau$ once again, producing yet another proof of Theorem \ref{tripop}.

\begin{rmk}
Dually to Corollary \ref{projV0}, one can also consider the copy of $V_{0}$ (or, by Remark \ref{degrees}, the representation $\det^{D}$ of $\operatorname{GL}_{2}(\mathbb{C})$) inside $V_{m} \otimes V_{n} \otimes V_{s}$ as the image of an appropriately defined map $\iota_{m,n,s}^{0}$. Indeed, the dual construction is to set $\iota_{m,n,s}^{0}$ to be the composition $(\iota_{m,n}^{s}\otimes\operatorname{Id}_{V_{s}})\circ\iota_{s,s}^{0}$, and this sub-representation is spanned by the image of $1 \in V_{0}$. Applying the duality from Proposition \ref{projform} twice, we get for $\lambda \in V_{m} \otimes V_{n}$ and $\mu \in V_{s}$ the equality
\begin{align*}
\langle\iota_{m,n,s}^{0}(1),\lambda\otimes\mu\rangle_{m,n,s} & =\big\langle(\iota_{m,n}^{s}\otimes\operatorname{Id}_{V_{s}})\big(\iota_{s,s}^{0}(1)\big),\lambda\otimes\mu\big\rangle_{m,n,s}= \\ & =\langle\iota_{s,s}^{0}(1),\pi_{m,n}^{s}(\lambda)\otimes\mu\rangle_{s,s}= \\
=\big\langle1,\pi_{s,s}^{0}\big(\pi_{m,n}^{s}(\lambda)\otimes\mu\big)\big\rangle_{0} & =\langle1,\pi_{m,n,s}^{0}(\lambda\otimes\mu)\rangle_{0}=\pi_{m,n,s}^{0}(\lambda\otimes\mu).
\end{align*}
In this sense $\iota_{m,n,s}^{0}$ is dual to $\pi_{m,n,s}^{0}$. Thus, if $\lambda=F \otimes G$ for the usual $F$ and $G$, and $\mu$ is the usual $H$, then $[f,g,h]_{m,n,s}=\pi_{m,n,s}^{0}(F \otimes G \otimes H)$ can also be expressed as $\langle\iota_{m,n,s}^{0}(1),F \otimes G\otimes H\rangle_{m,n,s}$. \label{iotamns}
\end{rmk}
Similarly, we can define the map $\pi_{m,n,s}^{0}$ from Corollary \ref{projV0} also as the composition $\pi_{m,m}^{0}\circ(\operatorname{Id}_{V_{m}}\otimes\pi_{n,s}^{m})$, and dually the map $\iota_{m,n,s}^{0}$ from Remark \ref{iotamns} is also given by $(\operatorname{Id}_{V_{m}}\otimes\iota_{n,s}^{m})\circ\iota_{m,m}^{0}$ (both with the resulting expressions for $[f,g,h]_{m,n,s}$ at $\tau\in\mathcal{H}$, via Remark \ref{formwithpi}). In fact, $\iota_{m,n,s}^{0}$ can be defined, canonically and symmetrically, by a formula that is related to the case $N=3$ in the proof of Theorem 2.4 in \cite{[Ku]}, namely sending $1 \in V_{0}$ to the element \[(v_\tau\otimes u\otimes 1-u\otimes v_\tau\otimes1)^{D-s}(v_\tau\otimes 1\otimes u-u\otimes1\otimes v_\tau)^{D-n}(1\otimes v_\tau\otimes u-1\otimes u\otimes v_\tau)^{D-m}\] of $V_{m} \otimes V_{n} \otimes V_{s}$ (one can verify that this formula agrees with the one arising from Remark \ref{iotamns}). The symmetric representation becomes useful in the study of quadrilinear and other multilinear operators, expounded upon in \cite{[MZ]}.

\smallskip

An issue that we have not yet treated here is that of uniqueness. For proving it, and for some applications below, we will be using the following properties.
\begin{lem}
Take $f\in\mathcal{M}_{k}(\Gamma)$ and $g\in\mathcal{M}_{\ell}(\Gamma)$, let $F\in\mathcal{M}_{k+m}(\Gamma,V_{m})$ and $G\in\mathcal{M}_{\ell+n}(\Gamma,V_{n})$ be the vector-valued modular forms associated with them via Theorem \ref{constVVMF}, and take some $s$ such that $(m,n,s)$ is representation-compatible, with sum $2D$. For any $0 \leq c \leq s$, denote by $\Xi_{c}$ the multiplier in front of $v_{\tau}^{s-c}u^{c}$ in $\pi_{m,n}^{s}(F \otimes G)$. Then the following assertions hold:
\begin{enumerate}[$(i)$]
\item $\Xi_{c}$ is a linear combination of the products $f^{(a)}g^{(b)}$ satisfying $a+b=D-c$. In particular, the only products showing up in $\pi_{m,n}^{s}(F\otimes G)$ are those for which the inequalities $m+n-D\leq a+b\leq D$ hold.
\item The expression $\Xi_{c}$ is a quasi-modular form of weight $k+\ell+m+n+s-2c$ and depth at most $s-c$ with respect to $\Gamma$. In particular, when $c=s$, the function $\Xi_{s}$ is a modular form of weight $k+\ell+m+n-s$.
\item The modular form of weight $k+\ell+m+n-s$ that is the multiplier $\Xi_{s}$ in front of $u^{s}$ is $\frac{(k+m-1)!}{(k+D-s-1)!}\frac{(\ell+n-1)!}{(\ell+D-s-1)!}[f,g]_{D-s}$. The depth of $\Xi_{c}$ from part $(ii)$ is the maximal value $s-c$ for every $c$ if and only if $\Xi_{s}\neq0$.
\end{enumerate} \label{supproj}
\end{lem}

\begin{proof}
Given $\tau\in\mathcal{H}$, the expression that we are evaluating is \[\sum_{a=0}^{m}\sum_{b=0}^{n}\textstyle{\binom{m}{a}\frac{(k+m-1)!}{(k+a-1)!}f^{(a)}(\tau)\binom{n}{b}\frac{(\ell+n-1)!}{(\ell+b-1)!}g^{(b)}(\tau) \pi_{m,n}^{s}(v_{\tau}^{a}u^{m-a} \otimes v_{\tau}^{b}u^{n-b})},\] and Proposition \ref{projform} shows that $\binom{m}{a}\binom{n}{b}\pi_{m,n}^{s}(v_{\tau}^{a}u^{m-a} \otimes v_{\tau}^{b}u^{n-b})$ is a multiple of $v_{\tau}^{s-D+a+b}u^{D-a-b}$ if $s\geq|m+n-2a-2b|$, and vanishes otherwise. In particular, the contributions to the coefficient of $v_{\tau}^{s-c}u^{c}$ are from those products in which $a+b=D-c$, so for given $s$ and $c$, we only consider $a$ and $b$ with this sum.

Now, we saw in the proof of Proposition \ref{projform} that given $a$ and $b$, the inequality $s\geq|m+n-2a-2b|$ required for the non-vanishing of $\pi_{m,n}^{s}(v_{\tau}^{a}u^{m-a} \otimes v_{\tau}^{b}u^{n-b})$ was equivalent to $0 \leq c \leq s$ for $c=D-a-b$, which is clearly equivalent to $D \geq a+b \geq D-s=m+n-D$. Since $f^{(a)}g^{(b)}$ appears only in the coefficient in front of $v_{\tau}^{a}u^{m-a} \otimes v_{\tau}^{b}u^{n-b}$ in $F \otimes G$, we deduce that only those for which the latter inequalities hold may show up in any of the expressions $\Xi_{c}$ appearing in $\pi_{m,n}^{s}(F\otimes G)$, establishing part $(i)$.

Now, Lemma \ref{homrep} implies that $F \otimes G\in\mathcal{M}_{k+\ell+m+n}(V_{m} \otimes V_{n})$ and thus $\pi_{m,n}^{s}(F \otimes G)\in\mathcal{M}_{k+\ell+m+n}(V_{s})$. By Theorem 2.3 of \cite{[Ze2]}, it corresponds to a quasi-modular form of weight $k+\ell+m+n+s$ and depth at most $s$, with the depth being $s$ if and only if the coefficient in front of $u^{s}$ does not vanish. As $\Xi_{c}$ is the coefficient in front of $v_{\tau}^{s-c}u^{c}$ in that vector-valued modular form, that theorem from \cite{[Ze2]} combined with Lemma 1.1 there imply part $(ii)$, as well as the second assertion in part $(iii)$.

Finally, Proposition \ref{projform} expresses $\pi_{m,n}^{s}(F \otimes G)$ as \[\sum_{a,b}\sum_{r}\textstyle{(-1)^{r}\binom{D-s}{r}\binom{D-n}{m-a-r}\binom{D-m}{b-r}\frac{(k+m-1)!}{(k+a-1)!}\frac{(\ell+n-1)!}{(\ell+b-1)!}f^{(a)} g^{(b)}v_{\tau}^{s-D+a+b}u^{D-a-b}},\] and for the coefficient $\Xi_{s}$ of $u^{s}$, whose formula we seek, we care about the terms in which $a+b=D-s=m+n-D$. As from $r \leq b$ and $m-a-r \leq D-n$ we get $m-a \leq D-n+b=m-a$, the only value of $r$ for which none of the binomial coefficients vanish is $r=b=m-a-(D-n)$, we substitute $b=D-s-a$ as well and obtain that \[\Xi_{s}=\sum_{a=0}^{D-s}\textstyle{(-1)^{D-s-a}\binom{D-s}{a}\frac{(k+m-1)!}{(k+a-1)!}\frac{(\ell+n-1)!}{(\ell+D-s-a-1)!}f^{(a)}g^{(D-s-a)}}.\] As Theorem \ref{RCreps} expresses this as $\frac{(k+m-1)!}{(k+D-s-1)!}\frac{(\ell+n-1)!}{(\ell+D-s-1)!}[f,g]_{D-s}$ (indeed modular of weight $k+\ell+2D-2s=k+\ell+m+n-s$), the remaining assertion in part $(iii)$ follows as well. This completes the proof of the lemma.
\end{proof}

\begin{rmk}
The quasi-modular form that is associated with the vector-valued modular form $\pi_{m,n}^{s}(F \otimes G)$ from the proof of Lemma \ref{supproj}, which is the coefficient of $v_{\tau}^{s}$ in it, takes, after substituting $q=D-s-r=n-D+a=n-b$, the explicit form \[\sum_{q=0}^{D-s}\textstyle{(-1)^{D-s-q}\binom{D-s}{q}\frac{(k+m-1)!}{(k+D-n+q-1)!}\frac{(\ell+n-1)!}{(\ell+n-q-1)!}f^{(D-n+q)}g^{(n-q)}}\] (as when $a+b=D$ there only the terms with $r=m-a=m-D+b$ survive). As this is not the (rescaled) derivative of order $s$ of $\Xi_{s}$ unless we are in the trivial case $s=0$ (and $m=n=D$), we deduce that $\pi_{m,n}^{s}(F \otimes G)$ is not constructed directly via the lifting of Theorem \ref{constVVMF}. \label{notder}
\end{rmk}

We can now prove the uniqueness results.
\begin{thm}
Let $(m,n,s)$ be a representation-compatible triple, and suppose the weights $k$, $\ell$, and $p$ are not non-positive integers.
\begin{enumerate}[$(i)$]
\item The space of bilinear differential operators $\mathcal{M}_{k}\times\mathcal{M}_{\ell}\to\mathcal{M}_{k+\ell+2m}$ of the form $(f,g)\mapsto\sum_{a,b\leq m}\kappa_{a,b}f^{(a)}g^{(b)}$ is 1-dimensional and spanned by $[\cdot,\cdot]_{m}$.
\item The space of trilinear operators $\mathcal{M}_{k}\times\mathcal{M}_{\ell}\times\mathcal{M}_{p}\to\mathcal{M}_{k+\ell+p+2D}$ of the form $(f,g,h)\mapsto\sum_{a,b,c}\upsilon_{a,b,c}f^{(a)}g^{(b)}h^{(c)}$, where $0 \leq a \leq m$, $0 \leq b \leq n$, and $0 \leq c \leq s$, is 1-dimensional and generated by $[\cdot,\cdot,\cdot]_{m,n,s}$.
\end{enumerate} \label{unique}
\end{thm}
We allow the coefficients $\kappa_{a,b}$ and $\upsilon_{a,b,c}$ in Theorem \ref{unique} to depend on the weights $k$, $\ell$, and $p$, but otherwise they are independent of $f$, $g$, and $h$.
\begin{rmk}
Theorem \ref{unique} is stated in terms of operators rather than individual spaces of functions, in order to make it independent of the non-vanishing of the space of modular forms of a given weight with respect to a particular group. The hypotheses on the weights are what guarantees, via Remarks \ref{BolG} and \ref{tripBol}, that this spanning operator is itself non-zero. These hypotheses are not sharp---see Remark \ref{notunique} below for their sharpening. For connecting to formulae arising from Bol's identity for products of modular forms, see Remarks \ref{BolandRC} and \ref{finalBol} below. \label{asops}
\end{rmk}

\begin{proof}
Throughout the proof, we use the interpretation of $\mathcal{M}_{k}$ from Remark \ref{formalops}. This means that the tuple $\{\kappa_{a,b}\}_{0 \leq a,b \leq m}$ represents the formal linear map sending $f$ and $g$ to $\sum_{a,b \leq m}\kappa_{a,b}f^{(a)}g^{(b)}$, such that if $f\in\mathcal{M}_{k}(\Gamma)$ and $g\in\mathcal{M}_{\ell}(\Gamma)$ for some group $\Gamma$ are general, then the resulting linear combination lies in $\mathcal{M}_{k+\ell+2m}$. With ``general'' here we mean that the set $\{f^{(a)}g^{(b)}\;|\;a,b\geq0\}$ is linearly independent. Similarly, the set $\{f^{(a)}g^{(b)}h^{(c)}\;|\;a,b,c\geq0\}$ should be linearly independent, and the tuple $\{\upsilon_{a,b,c}\}_{0 \leq a \leq m,0 \leq b \leq n,0 \leq c \leq s}$ represents a formal operator in the same manner, in the trilinear case.

Now take $F$ and $G$ to be the modular forms with representation $V_{m}$ that are respectively associated to $f$ and $g$ via Theorem \ref{constVVMF}. Then any linear combination of the derivatives from part $(i)$ is in fact also a linear combination of the coefficients of $F \otimes G$ (note that this creates the dependence on the weights, via the coefficients appearing in $F$ and $G$). Now, Lemma \ref{homrep} implies that the latter is a modular form of weight $k+\ell+2m$, and Theorem \ref{tpdecom}, Corollary \ref{decomemb}, and Proposition \ref{projform} together imply that we can write it as $\sum_{j=0}^{m}\iota_{m,m}^{2j}\big(C_{2j}\pi_{m,m}^{2j}(F \otimes G)\big)$, where $C_{2j}=\frac{m!^{2}(2j+1)!}{j!^{2}(m-j)!(m+j+1)!}$ is the coefficient arising from the representation-compatible triple $(m,m,2j)$, with $D=m+j$. Therefore any such linear combination is a linear combination of the components of $\big\{\pi_{m,m}^{2j}(F \otimes G)\big\}_{j=0}^{m}$.

But Lemma \ref{supproj} implies that for every such $j$, the coefficient in front of $v_{\tau}^{2j-c}u^{c}$ in $\pi_{m,m}^{2j}(F \otimes G)$, for any $0 \leq c\leq2j$, is a quasi-modular form of weight $k+\ell+2m+2j-2c$ and depth at most $2j-c$, and under the assumption on the weights and the generality of $f$ and $g$, part $(iii)$ of that lemma implies that the depth is exactly $2j-c$. Gathering all these coefficients varying across all the values of $j$, we get $(m+1)^{2}$ quasi-modular forms, no two of which have the same weight and depth. Hence the only combination of these expressions that is modular of the desired weight (and depth 0) is the one associated with $j=c=0$, which is $[f,g]_{m}$ and its scalar multiples. This proves part $(i)$.

For part $(ii)$ we argue in a similar manner, though we have less explicit formulae than the ones provided by Lemma \ref{supproj}. Given $0 \leq j \leq D$ (where $D=\frac{m+n+s}{2}$ as always), we set $r:=2j$, and then the fact that $(m,n,s)$ is representation-compatible implies that the integer $E=E_{j}$ from Definition \ref{Edef} is non-negative (indeed, we have $r\geq0$, $\frac{m+n+s-r}{2}=D-j\geq0$, and the inequalities from Lemma \ref{repcomp} imply the non-negativity of the remaining terms).

We take the modular forms $F\in\mathcal{M}_{k+m}(\Gamma,V_{m})$, $G\in\mathcal{M}_{\ell+n}(\Gamma,V_{n})$, and $H\in\mathcal{M}_{p+s}(\Gamma,V_{s})$ corresponding to $f$, $g$, and $h$ via Theorem \ref{constVVMF} as always, and note that by the assumptions on the weight and generality, the coefficients of $F \otimes G \otimes H$ are linearly independent. Now, for every $0 \leq j \leq D$ part $(i)$ of Theorem \ref{numofops} implies that the dimension of the space of equivariant homomorphisms $V_{m} \otimes V_{n} \otimes V_{s} \to V_{2j}$ has dimension $E_{j}+1$ over $\mathbb{C}$. Thus, from $F \otimes G \otimes H$ we obtain a space of modular forms of weight $k+\ell+p+2D$ and representation $V_{2j}$, of dimension $e_{j} \leq E_{j}+1$, which is related, via Theorem 2.3 of \cite{[Ze2]} again, to a space of quasi-modular forms of weight $k+\ell+p+2D+2j$ and depth at most $2j$. The coefficients on these vector-valued modular forms produce a space of dimension $(2j+1)e_{j}$, out of which we have, for every $0 \leq d\leq2j$, at most $e_{j}$ that are quasi-modular forms of weight $k+\ell+p+2D+2j-2d$ and depth at most $2j-d$.

Under the assumption that $f$, $g$, and $h$ are general, every non-zero equivariant homomorphism $V_{m} \otimes V_{n} \otimes V_{s} \to V_{2j}$ sends $F \otimes G \otimes H$ to a modular form with representation $V_{2j}$ such that none of its coefficients vanishes. It follows that $e_{j}=E_{j}+1$, and for every such $d$ we get a space of dimension $E_{j}+1$ of quasi-modular forms of weight $k+\ell+p+2D+2j-2d$ and depth precisely $2j-d$. As the weight and the depth determine $j$ and $d$, in order for this linear combination to produce a modular form of weight $k+\ell+p+2D$ (and depth 0), we must take $j=d=0$. But as $0 \leq E_{j}\leq2j$, we deduce that with $j=0$ the dimension of such modular forms among those arising from $F \otimes G \otimes H$ is $E_{0}+1=1$. Hence the subspace of modular forms of weight $k+\ell+p+2D$ is 1-dimensional, and as we saw that $[f,g,h]_{m,n,s}$ lies in this space (and is non-zero under our assumption), it generates it. This proves the theorem.
\end{proof}

\begin{rmk}
The assumptions on the weights in Theorem \ref{unique} can be relaxed as follows. Part $(i)$ holds in general, except for the setting in which both $k$ and $\ell$ are integers between 0 and $1-m$, and $m+k+\ell-2<0$. Then Remark \ref{BolG} implies that $[f,g]_{m}=0$, but the combinations $[f^{(1-k)},g]_{m+k-1}$ and $[f,g^{(1-\ell)}]_{m+\ell-1}$ produce expressions as desired (this is precisely the case in Theorem 1.3 of \cite{[Ze3]}, with $d=e=0$, where the space of solutions is 2-dimensional). Part $(ii)$ is valid whenever $k\not\in\mathbb{Z}\cap[1-m,0]$, $\ell\not\in\mathbb{Z}\cap[1-n,0]$, and $p\not\in\mathbb{Z}\cap[1-s,0]$. Then Theorem \ref{unique} is related to the proof of (the beginning of) Proposition \ref{symmetry}, as it immediately implies that any two differential operators with tight differentiation bounds must be constant multiples of one another. It is likely that uniqueness still holds for every choice of weights $(k,\ell,p)$ in which the operator does not vanish identically (in a similar manner to Remark \ref{tripBol}), and otherwise the space of operators can have dimension two (or three), but the authors have not verified this in detail. \label{notunique}
\end{rmk}

\begin{rmk}
There are cases where the hypotheses on the individual weights in Theorem \ref{unique} are satisfied, but Bol's identity on a combination of the weights can still produce differential operators. For example, if $k$ and $\ell$ are not integers, but their sum is a non-positive integer $1-m$ for some $m\geq1$, then $fg$ is modular of that non-positive integral weight, and hence, by Bol's identity, its derivative of order $m$ is modular of weight $1+m$. This derivative is a combination of derivatives of $f$ and $g$, of total order $m$. To compare it with Theorem \ref{RCreps}, we set $k:=1-m-\ell$, and then the quotient $\frac{(k+m-1)!}{(k+r-1)!}=\frac{(-\ell)!}{(r-m-\ell)!}$ becomes, by inverting the signs, $(-1)^{m-r}\frac{(\ell+m-r-1)!}{(\ell-1)!}$. Then $[f,g]_{m}$ takes the value \[\sum_{r=0}^{m}\textstyle{(-1)^{m-r}\binom{m}{r}(-1)^{m-r}\frac{(\ell+m-r-1)!}{(\ell-1)!}\frac{(\ell+m-1)!}{(\ell+m-r-1)!}f^{(r)}g^{(m-r)}}=\frac{(\ell+m-1)!}{(\ell-1)!}(fg)^{(m)}.\] The only case where this coefficient vanishes is when $1-m\leq\ell\leq0$, and $\ell$ is an integer, hence the same applies for $k$ and $m+k+\ell-2=-1<0$. As this is contained in the case excluded in Remark \ref{notunique} (via Remark \ref{BolG}), we deduce that $(fg)^{(m)}$ is indeed a multiple of $[f,g]_{m}$, as part $(i)$ of Theorem \ref{unique} asserts. More generally, if $k+\ell=1-w$ and $w>2e\geq0$ are integers, then Bol's identity shows that the derivative of order $w-2e$ of the modular form $[f,g]_{e}$, of weight $1-w+2e$, is a modular form of weight $1+w-2e$, involving derivatives of $f$ and $g$ whose total order is $w-e$. We thus take $m:=w-e$ so that $0 \leq e<m$, and by setting $k:=1-e-m-\ell$ (so that $k+\ell=1-w$) we can compare the coefficients of $fg^{(m)}$ in $[f,g]_{m}$ and in $\big([f,g]_{e}\big)^{(m-e)}$. Then we deduce from Theorem \ref{unique} that $[f,g]_{m}=\frac{(\ell+m-1)!}{(\ell+e-1)!}\big([f,g]_{e}\big)^{(m-e)}$. As the multiplier vanishes only when both $k$ and $\ell$ are integers between $1-m$ and $-e\leq0$ and $m+k+\ell-2=-1-e<0$, this is again excluded in Remark \ref{notunique} (in fact, this covers all the possible situations excluded there), and we can indeed apply Theorem \ref{unique} in every other case. \label{BolandRC}
\end{rmk}
The last equality in Remark \ref{BolandRC} can also be verified directly, but the combinatorics of the binomial coefficients there are a bit more involved. While this situation does not produce interesting results for the trilinear operators from Theorem \ref{tripop} (because they require the two parameters $m$ and $n$ for $f$ and $g$), plugging the expression from that remark into Proposition \ref{twiceRC} (with $t=m$) produces an expression for $[[f,g]_{e}^{(m-e)},h]_{q}$ in terms of $\big\{[f,g,h]_{m+q-s,m+q,s}\big\}_{s=0}^{q}$.
\begin{rmk}
In the case of three modular forms, the natural situation for considering Bol's identity is where $k+\ell+p$ is a non-positive integer $1-w$, but no two of $k$, $\ell$, and $p$ sum to a non-positive integer. Take a representation-compatible triple $(m,n,s)$, with $m+n+s=2D$ as always, and assume that $w\geq2D$, so that $w=2D+N$ for some positive integer $N$. Then the modular form $[f,g,h]_{m,n,s}$ has weight $1-N$, and we deduce from Bol's identity that $[f,g,h]_{m,n,s}^{(N)}$ is a modular form of weight $1+N=k+\ell+p+2D+2N$, in which the degrees of the derivatives of $f$, $g$, and $h$ are bounded by $\hat{m}:=m+N$, $\hat{n}:=n+N$, and $\hat{s}:=s+N$ respectively. With the degree $\hat{D}=D+N$ of the operator, the number $\hat{r}$ such that $\hat{m}+\hat{n}+\hat{s}=2\hat{D}+\hat{r}$ is $N$. Representation-compatibility of $(m,n,s)$ implies that the other terms in Definition \ref{Edef} are at least $N$ as well (see the inequalities in Lemma \ref{repcomp}), so the value of $E$ is also $N$. As we are in case $(iv)$ of Lemma \ref{valofE}, the relevant operators spanning $[f,g,h]_{m,n,s}^{(N)}$ correspond to the triples $(\tilde{m},\tilde{n},\tilde{s})$ with $m\leq\tilde{m} \leq m+N$, $n\leq\tilde{n} \leq n+N$, $s\leq\tilde{s} \leq s+N$, and $\tilde{m}+\tilde{n}+\tilde{s}=2D+2N$. There are $\binom{N+2}{2}>1$ such operators, spanning a space of dimension $N+1>1$, hence there is no uniqueness in this case. As a basis for this vector space we can take, for example, the expressions $\{[f,g,h]_{m+N-q,n+N,s+q}\}_{q=0}^{N}$ (for $m=n=s=0$ this reduces, after replacing $N$ by $D$, to the basis from Corollary \ref{span}). \label{finalBol}
\end{rmk}

\medskip

\noindent\textsc{Mathematics Department, Harvard University, Cambridge, MA 02138, USA}

\noindent E-mail address: mandelshtam@math.harvard.edu

\noindent\textsc{Einstein Institute of Mathematics, the Hebrew University of Jerusalem, Edmund Safra Campus, Jerusalem 91904, Israel}

\noindent E-mail address: zemels@math.huji.ac.il

\end{document}